\documentclass[reqno,11pt]{amsart}

\usepackage[T1]{fontenc}
\usepackage{lmodern}
\usepackage{microtype}
\usepackage[letterpaper,hmargin=1.25in,vmargin=0.9in]{geometry}

\usepackage{mathtools}
\usepackage{amssymb}
\usepackage{mathrsfs}
\usepackage[unicode,hidelinks]{hyperref}

\allowdisplaybreaks[1]
\newcommand{\R}{\mathbb{R}}
\newcommand{\Z}{\mathbb{Z}}
\DeclareMathOperator{\rk}{rk}
\DeclareMathOperator{\vol}{vol}
\DeclareMathOperator{\diam}{diam}
\newcommand{\spanR}{\operatorname{span}_{\mathbb R}}

\newcommand{\NLat}{\mathcal{L}}
\newcommand{\firstmin}{\lambda_1}
\newcommand{\thresholdkernel}{P}
\newcommand{\concentration}{\mathcal C}
\newcommand{\criticaldet}{\Delta}
\newcommand{\latticedensity}{\delta^{\mathrm l}}

\newcommand{\doi}[1]{DOI: \href{https://doi.org/#1}{\nolinkurl{#1}}}

\theoremstyle{plain}
\newtheorem{theorem}{Theorem}[section]
\newtheorem{proposition}[theorem]{Proposition}
\newtheorem{lemma}[theorem]{Lemma}
\newtheorem{corollary}[theorem]{Corollary}

\theoremstyle{definition}
\newtheorem{definition}[theorem]{Definition}

\theoremstyle{remark}
\newtheorem{remark}[theorem]{Remark}

\numberwithin{equation}{section}

\newcommand{\PaperTitle}{Packing Minima and Canonical Record Flags}
\newcommand{\PaperShortTitle}{Canonical Record Flags}
\newcommand{\PaperKeywords}
  {packing minima, canonical filtration, normed lattices, transference, lattice points, lattice packings}

\title[\PaperShortTitle]{\PaperTitle}

\author{Ruotong Shi}
\address{School of Mathematical Sciences, Nanjing Normal University,
  Nanjing 210046, China}

\author{Fei Xue}
\address{School of Mathematical Sciences, Nanjing Normal University,
  Nanjing 210046, China}
\email{05429@njnu.edu.cn}

\date{17 December 2026}

\hypersetup{
  pdftitle={\PaperTitle},
  pdfauthor={Ruotong Shi and Fei Xue},
  pdfsubject={Geometry of numbers},
  pdfkeywords={\PaperKeywords}
}

\begin{document}

\begin{abstract}
We construct a canonical filtration of a normed lattice from its packing minima. The block ranks explain the common exponents in a lattice-point bound and a Davenport-type volume bound. Dilating a basis along the flag proves both inequalities. The canonical flag minimizes both products among flags with nondecreasing block minima. A minimax formula yields transference for the record envelope. In a family of counterexamples to pointwise transference, the envelope bound is attained at every interior index. Applying the filtration to the dual lattice gives two complementary bounds. Boxes attain all four bounds simultaneously for every prescribed packing profile. Even for Euclidean lattices of rank three, either flag can give the sharper estimate.
\end{abstract}

\maketitle

\section{Introduction}\label{sec:introduction}

Packing minima can increase and decrease with the index. The lattice-point bound of Henk, Schymura and Xue \cite{HenkSchymuraXue2021} and the Davenport-type volume bound of Han, Henk and Xue \cite{HanHenkXue2026} select the same strict records of these minima, with the same exponents. Which lattice subspaces give rise to these records, and why do they enter both products with the same multiplicities?

The Harder--Narasimhan filtration of a Euclidean lattice organizes its sublattices by normalized covolume. For arbitrary normed lattices we use the first minima of primitive quotients to construct a canonical filtration. Its successive blocks recover the strict records, and their ranks give the common exponents. Passing to the dual lattice gives a second filtration and complementary bounds for both problems. For Euclidean lattices we compare the packing filtration with the determinant filtration.

Let $\NLat=(V,\Lambda,B)$ be a normed lattice of rank $n$: $\Lambda$ is a
full-rank lattice in the real vector space $V$, and $B$ is an
origin-symmetric convex body serving as the unit ball. We reserve $E$ for
a Euclidean lattice, whose norm comes from an inner product, and $Q$ for
an ellipsoid when comparing unit balls. The letters $G,H$ denote blocks
or other induced normed lattices; they carry Euclidean norms whenever the
ambient lattice is Euclidean. Write
\[
  \lVert x\rVert_{\NLat}=\inf\{r>0:x\in rB\},
  \qquad
  \firstmin(\NLat)=\min_{0\neq x\in\Lambda}\lVert x\rVert_{\NLat}.
\]
A sublattice $A\subseteq\Lambda$ is \emph{primitive} if
$A=\Lambda\cap\spanR A$. The quotient $\NLat/A$ carries the lattice
$\Lambda/A$ and the norm
$\lVert x+\spanR A\rVert=\inf_{y\in\spanR A}\lVert x+y\rVert_{\NLat}$.
We use $\firstmin(0)=+\infty$.
For $1\leq j\leq n$, set
\begin{equation}\label{eq:record-minimum}
  p_j(\NLat)=\max\{\firstmin(\NLat/A):A\subseteq\Lambda\text{ primitive},\
                                      \rk(\NLat/A)=j\}.
\end{equation}
These are packing minima in normed-lattice notation. For attainment see \cite[Lemma~2.1]{HenkSchymuraXue2021} and \cite[Proposition~2.1]{HanHenkXue2026}. Their relation to the
convex-body normalization used in the two cited papers is given below.
The dual normed lattice is $\NLat^*=(V^*,\Lambda^*,B^\circ)$, where
\[
 B^\circ=\{v\in V^*:|v(x)|\leq1\text{ for every }x\in B\},
 \qquad \Lambda^*=\{v\in V^*:v(\Lambda)\subseteq\Z\}.
\]

A nonzero normed lattice $G$ is \emph{packing-semistable} if every nonzero
primitive quotient of $G$ has first minimum at most $\firstmin(G)$.
Thus the lattice-point separation in every nonzero primitive quotient is
bounded by that of $G$. The following formulation makes the record flag
explicit.

\begin{theorem}[The canonical record flag]\label{thm:intro-record-flag}
Every nonzero normed lattice $\NLat$ has a unique primitive flag
\begin{equation}\label{eq:intro-flag}
  0=\Lambda_0\subsetneq\Lambda_1\subsetneq\cdots
  \subsetneq\Lambda_m=\Lambda
\end{equation}
whose blocks $G_i=\Lambda_i/\Lambda_{i-1}$ are packing-semistable and satisfy
\begin{equation}\label{eq:intro-profile}
  a_i=\firstmin(G_i),\qquad d_i=\rk G_i,
  \qquad a_1<\cdots<a_m.
\end{equation}
Put $s_i=d_i+\cdots+d_m$ and $s_{m+1}=0$. Then
\begin{equation}\label{eq:intro-records}
  p_{s_i}(\NLat)=a_i,
  \qquad p_j(\NLat)\leq a_i\quad(s_{i+1}<j\leq s_i).
\end{equation}
Moreover, $\NLat/\Lambda_{i-1}$ is the unique quotient of rank $s_i$ attaining
$p_{s_i}(\NLat)$, in the sense that its primitive kernel is uniquely determined.
\end{theorem}

The pairs $(s_i,a_i)$ are precisely the new strict maxima when
$p_n,p_{n-1},\ldots,p_1$ are read in that order. We call the ordered data
$((a_1,d_1),\ldots,(a_m,d_m))$ the \emph{packing profile}. The profile
records the strict maxima and their jump lengths in this scan. The
geometric flag is recovered from the uniquely maximizing record quotients.

The common-projection construction of Henk, Schymura and Xue \cite[Lemma~4.4 and Remark~4.5]{HenkSchymuraXue2021} already gives uniqueness at the next strict record after $p_n$, when such a record exists. Their subspace lies in every maximizing kernel at that record and has the same dimension. Iteration in the quotient recovers the flag. We describe all its stages by thresholds and study their behavior under maps.

For $t\geq0$, define
\[
  \thresholdkernel_t(\NLat)=
  \bigcap\{A\subseteq\Lambda:A\text{ primitive},\
                                  \firstmin(\NLat/A)>t\}.
\]
This is itself the smallest primitive sublattice whose quotient has first
minimum greater than $t$. It is the stage $\Lambda_i$ whenever
$a_i\leq t<a_{i+1}$, with $a_0=0$ and $a_{m+1}=+\infty$.

Write
\[
 \widehat p_j(\NLat)=\max_{j\leq q\leq n}p_q(\NLat),\qquad
 M(F)=\max_{1\leq q\leq\rk F}p_q(F),\qquad M(0)=0.
\]
The record envelope $\widehat p_j$ is constant on each interval
$s_{i+1}<j\leq s_i$, with value $a_i$.

\begin{theorem}[A sublattice minimax formula]\label{thm:intro-minimax}
For every rank-$n$ normed lattice $\NLat$ and $1\leq k\leq n$,
\begin{equation}\label{eq:intro-minimax}
 \widehat p_{n-k+1}(\NLat)
 =\min_{\substack{A\subseteq\Lambda\ \mathrm{primitive}\\\rk A=k}}M(A).
\end{equation}
Every complete flag obtained by successively choosing a shortest quotient
vector attains these minima simultaneously. At
$k=d_1+\cdots+d_i$, the unique minimizer is $\Lambda_i$.
\end{theorem}

These flags arise from generalized Korkine--Zolotarev bases \cite[Introduction, p.~6]{HenkSchymuraXue2021}. In the Euclidean case, Ordentlich, Erez and Nazer \cite[proof of Theorem~3, (26)]{OrdentlichErezNazer2013} show that such a basis minimizes the largest Gram--Schmidt length in each prefix. For arbitrary norms we identify the optimal values with the packing records and recover the flag at their jumps. In particular, $\thresholdkernel_t(\NLat)$ is the largest primitive sublattice $A$ with $M(A)\leq t$.

The threshold construction is compatible with bounded maps. If a
lattice-preserving linear map $f:\NLat\to \NLat'$ has operator norm at most $L>0$,
then
\[
 f(\thresholdkernel_t(\NLat))\subseteq\thresholdkernel_{Lt}(\NLat').
\]
In particular, two norms on the same underlying lattice, within factors
$e^{\pm\varepsilon}$ with $\varepsilon\geq0$, give
\[
 \thresholdkernel_{e^{-\varepsilon}t}(\NLat)
 \subseteq\thresholdkernel_t(\NLat')
 \subseteq\thresholdkernel_{e^{\varepsilon}t}(\NLat).
\]
A gap $e^{2\varepsilon}a_i<a_{i+1}$ therefore preserves $\Lambda_i$ as
a stage of the perturbed flag. These properties and exact compatibility
with threshold quotients are proved in
Section~\ref{sec:filtration-transfer}.

This filtration also has a slope interpretation. On nonzero primitive
subquotients, $\mu(X/Y)=-\log\firstmin(X/Y)$ satisfies Li's strong slope
inequality for comparable pairs \cite{Li2024}, and its semistable objects are exactly the ones used here.
Chen and Jeannin's convex-payoff formalism gives the same filtration
\cite{ChenJeannin2023}. Harder and Narasimhan introduced their filtration for vector bundles
\cite{HarderNarasimhan1975}; determinant slopes for lattices appear in
\cite{Stuhler1976,Grayson1984}.
We give the elementary construction first and verify the slope
correspondence afterwards.

For a Euclidean lattice $E$, both filtrations are available. A
determinant-semistable lattice $G$ satisfies
$(\det A)^{1/\rk A}\geq(\det G)^{1/\rk G}$ for every nonzero primitive
sublattice $A$. The determinant Harder--Narasimhan filtration of $E$ has such blocks
with increasing normalized covolumes. Let $D_t(E)$ denote the prefix
containing the blocks whose normalized covolumes are at most $t$.
We prove the threshold comparison
\begin{equation}\label{eq:intro-hn-comparison}
 \thresholdkernel_t(E)\subseteq D_t(E)
 \subseteq\thresholdkernel_{\Gamma_n t}(E),
 \qquad \Gamma_n=\max_{1\leq d\leq n}\sqrt{\gamma_d},
\end{equation}
where $\gamma_d=\sup_L\firstmin(L)^2/(\det L)^{2/d}$ is the Hermite
constant in rank $d$. Theorem~\ref{thm:hn-comparison} refines the second
inclusion using the ranks of the individual determinant blocks.
In particular, the two filtrations coincide when all determinant blocks
have rank one. Remark~\ref{rem:determinant-comparison} exhibits different
flags in rank three.

Henk, Schymura and Xue \cite[Conjecture~2.2]{HenkSchymuraXue2021} proposed a transference inequality for each pair of complementary packing minima. In the Euclidean case it follows from a comparison of minimum covolumes.
\begin{theorem}[Euclidean packing transference]
\label{thm:intro-euclidean-transference}
For every rank-$n$ Euclidean lattice $E$,
\begin{equation}\label{eq:intro-euclidean-transference}
 p_j(E)p_{n-j+1}(E^*)\geq1\qquad(1\leq j\leq n).
\end{equation}
The constant is sharp at every index.
\end{theorem}

The proof in Section~\ref{sec:euclidean-comparison} uses the ratio of the minimum sublattice covolumes in consecutive ranks. V\'azquez Velasco \cite{VazquezVelasco2026} gives the same argument for Euclidean lattices and constructs, for each $n\geq3$, a cyclic perturbation of the Euclidean ball for which pointwise transference fails at every interior index.

For arbitrary norms, Theorem~\ref{thm:intro-minimax} gives
\begin{equation}\label{eq:intro-weak-transference}
 \widehat p_j(\NLat)p_{n-j+1}(\NLat^*)\geq1.
\end{equation}
At both ends of every record interval one can replace $\widehat p_j$ by $p_j$. This gives pointwise transference at every index if all blocks of $\NLat$, or all blocks of $\NLat^*$, have rank at most two. Proposition~\ref{prop:cyclic-minima} gives all packing minima and all maximizing kernels for the cyclic examples. Each flag has just one block. For every $2\leq j\leq n-1$ we obtain
\[
 p_j(\NLat)p_{n-j+1}(\NLat^*)<1
 =\widehat p_j(\NLat)p_{n-j+1}(\NLat^*)
 =p_j(\NLat)\widehat p_{n-j+1}(\NLat^*).
\]
Thus replacing either factor by its record envelope gives equality at every index where pointwise transference fails.

We return to the lattice-point and volume bounds. Let $K\subset V$ be an
arbitrary full-dimensional convex body. For an
auxiliary Euclidean inner product, write
\begin{equation}\label{eq:rho-normalization}
  \rho_j(K,\Lambda)=
  \max_L\lambda_1\bigl((K-K)|L^\perp,\Lambda|L^\perp\bigr),
  \qquad 1\leq j\leq n,
\end{equation}
where $L$ runs through the $(n-j)$-dimensional lattice subspaces and the vertical bar denotes orthogonal projection. Projection realizes the quotient norm in \eqref{eq:record-minimum}, so the maximum is attained and its value is independent of the auxiliary inner product. Put $D=K-K$, $B_K=D/2$ and $\NLat_K=(V,\Lambda,B_K)$. We use the convention of Henk, Schymura and Xue (HSX) \cite{HenkSchymuraXue2021}. Han, Henk and Xue (HHX) \cite[Section~2, Proposition~2.1]{HanHenkXue2026} take the difference body itself as the argument. Thus
\[
 \rho_j(K,\Lambda)=\rho_j^{\mathrm{HSX}}(K,\Lambda)
 =\rho_j^{\mathrm{HHX}}(D,\Lambda)=\tfrac12 p_j(\NLat_K).
\]
In particular $a_i=2\rho_{s_i}(K,\Lambda)$. The lattice $\NLat_K$ is Euclidean precisely when $B_K$ is an ellipsoid.

Let $\latticedensity(K)$ denote the supremum of the densities of lattice
packings of translates of $K$. With the same canonical block data, \cite[Theorem~4.6]{HenkSchymuraXue2021} and \cite[Theorem~3.4]{HanHenkXue2026} read as follows.

\begin{theorem}[Two packing-minima products]
\label{thm:intro-classical-products}
With the notation above,
\begin{align}
  \#(K\cap\Lambda)
  &\leq\prod_{i=1}^m
  \left(\left\lfloor\frac1{\rho_{s_i}(K,\Lambda)}\right\rfloor+1\right)^{d_i},
  \label{eq:intro-HSX}\\
  \frac{\vol_n(K)}{\det\Lambda}
  &\leq\latticedensity(K)
        \prod_{i=1}^m\rho_{s_i}(K,\Lambda)^{-d_i}.
  \label{eq:intro-HHX}
\end{align}
\end{theorem}

We prove both estimates by dilating an adapted basis along a primitive flag. Integral dilations separate the lattice points of $K$ into distinct residue classes, while real dilations give an admissible lattice for the difference body. The same block ranks therefore occur in both products. Among flags with nondecreasing block minima the canonical flag minimizes both bounds. Theorem~\ref{thm:optimal-flag} characterizes all minimizing flags for each bound.

The canonical flag of $\NLat_K^*$ gives a second flag in $\Lambda$ by taking annihilators. Let $H_1,\ldots,H_\ell$ be the canonical blocks of $\NLat_K^*$, with ranks $e_\nu=\rk H_\nu$. These ranks can differ from the $d_i$. The unit ball of $\NLat_K^*$ is $2D^\circ$. The primal record envelope takes a maximum over a final segment of indices. In each polar block $H$ we take a minimum over an initial segment, writing
\[
 \check p_j(H)=\min_{1\leq h\leq j}p_h(H)
 \qquad (1\leq j\leq\rk H).
\]

\begin{theorem}[Polar packing-minima products]\label{thm:intro-polar-count}
For every full-dimensional convex body $K\subset V$ and full-rank lattice $\Lambda\subset V$,
\begin{align}
 \#(K\cap\Lambda)
 &\leq\prod_{\nu,j}\bigl(\lfloor2\check p_j(H_\nu)\rfloor+1\bigr)
 \leq\prod_{k=1}^n\bigl(\lfloor2\rho_k(D^\circ,\Lambda^*)\rfloor+1\bigr),
 \label{eq:intro-polar-count}\\
 \frac{\vol_n(K)}{\latticedensity(K)\det\Lambda}
 &\leq\prod_{\nu,j}2\check p_j(H_\nu)
 \leq\prod_{k=1}^n2\rho_k(D^\circ,\Lambda^*),
 \label{eq:intro-polar-volume}
\end{align}
where $1\leq\nu\leq\ell$ and $1\leq j\leq e_\nu$. Every prescribed packing profile is realized by a box $K$ and a lattice $\Lambda$ for which equality holds throughout this theorem and Theorem~\ref{thm:intro-classical-products}.
\end{theorem}

Theorem~\ref{thm:intro-classical-products} and \eqref{eq:intro-weak-transference} already give the global polar bounds on the right. For the intermediate products we apply the primal bounds to each $H_\nu^*$ and use
\[
 \frac{1}{\widehat p_{e_\nu-j+1}(H_\nu^*)}
 \leq\check p_j(H_\nu)\leq\min\{p_1(H_\nu),p_j(H_\nu)\}
 \qquad(1\leq j\leq e_\nu).
\]
Indeed, the left side is nonincreasing in $j$ and is at most $p_j(H_\nu)$ by \eqref{eq:intro-weak-transference}. This explains why the minimum starts afresh in each polar block.

When $\NLat_K$ and $\NLat_K^*$ are both packing-semistable, the primal record product and the product in the polar running minima agree factor by factor, as in the cyclic examples of Proposition~\ref{prop:cyclic-minima}. Even for Euclidean lattices of rank three, either flag can give the smaller bound for counting or volume.

Sections~\ref{sec:filtration-transfer} and~\ref{sec:record-duality} develop the filtration and its duality theory. Section~\ref{sec:euclidean-comparison} treats Euclidean lattices. Section~\ref{sec:products} proves the four bounds and compares the two flags.

\section{The canonical record flag}
\label{sec:filtration-transfer}

Throughout this section, $\NLat=(V,\Lambda,B)$ has an arbitrary norm.
We construct its canonical packing flag from shortest vectors in successive
quotients.  Its threshold description gives exact quotient compatibility and
controls the flag under bounded maps and perturbations of the norm. We also give a Harder--Narasimhan interpretation and explain how to pass from bounds on semistable blocks to products over the flag.

For a primitive sublattice $A\subseteq\Lambda$, put
$A_{\R}=\spanR A$.  Primitivity means
\begin{equation}\label{eq:primitive}
  A=\Lambda\cap A_{\R}.
\end{equation}
We shall use two elementary consequences.  If $A$ and $C$ are primitive in
$\Lambda$, then $A\cap C$ is primitive in both $A$ and $C$.  Indeed, if a
multiple of $x\in A$ lies in $C$, primitivity of $C$ implies $x\in C$.
Also, if $D\subseteq C$ are primitive in $\Lambda$, then $C/D$ is primitive
in $\Lambda/D$, since the remaining quotient is $\Lambda/C$.
The restriction of $\NLat=(V,\Lambda,B)$ to $A_{\R}$ has unit ball
$B\cap A_{\R}$.  If $q:V\to V/A_{\R}$ is the quotient map, then
\begin{equation}\label{eq:quotient-object}
  \NLat/A=(V/A_{\R},\Lambda/A,qB),
  \qquad
  \lVert qx\rVert_{\NLat/A}
  =\inf_{y\in A_{\R}}\lVert x+y\rVert_{\NLat}.
\end{equation}
Successive quotients agree with the direct quotient.  We use
$\firstmin(0)=+\infty$.

\begin{lemma}[Extension clearance]\label{lem:extension-clearance}
For every primitive $A\subseteq\Lambda$,
\begin{equation}\label{eq:extension-clearance}
  \firstmin(\NLat)
  \geq\min\{\firstmin(A),\firstmin(\NLat/A)\}.
\end{equation}
\end{lemma}

\begin{proof}
If $0\neq x\in\Lambda$ lies in $A$, then
$\lVert x\rVert_{\NLat}\geq\firstmin(A)$.  Otherwise its class in $\Lambda/A$
is nonzero, and \eqref{eq:quotient-object} gives
$\lVert x\rVert_{\NLat}\geq\firstmin(\NLat/A)$.  Taking the minimum over $x$ proves
the assertion.
\end{proof}

For $t\geq0$, consider the family
\begin{equation}\label{eq:threshold-family}
  \mathscr K_t(\NLat)=
  \{A\subseteq\Lambda:A\text{ is primitive and }
                         \firstmin(\NLat/A)>t\}.
\end{equation}
It is nonempty because $\Lambda\in\mathscr K_t(\NLat)$.

\begin{lemma}[Intersection lemma]\label{lem:intersection}
If $A,C\subseteq\Lambda$ are primitive, then
\begin{equation}\label{eq:intersection-minimum}
  \firstmin(\NLat/(A\cap C))
  \geq
  \min\{\firstmin(\NLat/A),\firstmin(\NLat/C)\}.
\end{equation}
Consequently, $\mathscr K_t(\NLat)$ is closed under arbitrary intersections.
\end{lemma}

\begin{proof}
Let $x\in\Lambda\setminus(A\cap C)$.  If $x\notin A$, the quotient map from
$\NLat/(A\cap C)$ to $\NLat/A$ has norm at most $1$, so
\[
  \lVert x+(A\cap C)_{\R}\rVert_{\NLat/(A\cap C)}
  \geq\lVert x+A_{\R}\rVert_{\NLat/A}
  \geq\firstmin(\NLat/A).
\]
The case $x\notin C$ is analogous. At least one case occurs, proving
\eqref{eq:intersection-minimum}.

Finite intersections therefore remain in $\mathscr K_t(\NLat)$.  The empty
intersection is $\Lambda\in\mathscr K_t(\NLat)$.  For a nonempty subfamily
$\mathscr A\subseteq\mathscr K_t(\NLat)$, choose among its finite intersections
one, say $I$, of minimum dimension.  By minimality, $I\cap A$ has the same
rank as $I$ for every $A\in\mathscr A$; since it is primitive in $I$, one
has $I\cap A=I$.  Hence $I=\bigcap_{A\in\mathscr A}A$.  Moreover,
primitive sublattices are intersections of $\Lambda$ with rational
subspaces, and a finite intersection of rational subspaces is rational.
The assertion follows.
\end{proof}

Define the \emph{threshold kernel}
\begin{equation}\label{eq:threshold-kernel}
  \thresholdkernel_t(\NLat)=\bigcap_{A\in\mathscr K_t(\NLat)}A.
\end{equation}
By Lemma~\ref{lem:intersection}, this kernel itself belongs to
$\mathscr K_t(\NLat)$: it is the least primitive sublattice whose quotient has
first minimum greater than $t$.  Also, $\thresholdkernel_t(\NLat)$ increases
with $t$, since $\mathscr K_s(\NLat)\subseteq\mathscr K_t(\NLat)$ for $s\geq t$.

\begin{definition}\label{def:packing-semistable}
A nonzero normed lattice $G$ is \emph{packing-semistable} if
\begin{equation}\label{eq:semistable}
  \firstmin(G/H)\leq\firstmin(G)
\end{equation}
for every proper primitive sublattice $H$ of its lattice.
\end{definition}

\begin{lemma}[The first block]\label{lem:first-block}
Let $\NLat\ne0$, $a=\firstmin(\NLat)$ and $A=\thresholdkernel_a(\NLat)$. Then $A\neq0$,
\begin{equation}\label{eq:first-block-data}
  \firstmin(A)=a,
  \qquad
  \firstmin(\NLat/A)>a\quad\text{if }A\neq\Lambda,
\end{equation}
and $A$ is packing-semistable.  It contains every primitive
packing-semistable sublattice $F\subseteq\Lambda$ with
$\firstmin(F)=a$.
\end{lemma}

\begin{proof}
Every member $C$ of $\mathscr K_a(\NLat)$ contains every shortest vector of
$\NLat$: a shortest vector outside $C$ would give a nonzero class of norm at
most $a$ in $\NLat/C$.  Hence $A$ contains a shortest vector,
$\firstmin(A)=a$, and the second part of \eqref{eq:first-block-data} follows
from $A\in\mathscr K_a(\NLat)$.

Suppose that $H\subsetneq A$ is primitive in $A$ and
$\firstmin(A/H)>a$.  Both $A/H$ and $\Lambda/A$ are torsion-free, and
$(\Lambda/H)/(A/H)=\Lambda/A$; hence $\Lambda/H$ is torsion-free and $H$
is primitive in $\Lambda$.  Applying
Lemma~\ref{lem:extension-clearance} inside $\NLat/H$ gives
\[
  \firstmin(\NLat/H)
  \geq\min\{\firstmin(A/H),\firstmin(\NLat/A)\}>a.
\]
Then $H\in\mathscr K_a(\NLat)$, contrary to
$A=\thresholdkernel_a(\NLat)\subseteq H$.  Thus $A$ is semistable.

Finally, let $F$ be as in the statement and let
$C\in\mathscr K_a(\NLat)$.  If $F\nsubseteq C$, then
$F\cap C$ is primitive in $F$, so $F/(F\cap C)$ is a nonzero quotient of
$F$.  Semistability gives it a
nonzero vector of norm at most $a$.  Its image in $\NLat/C$ is nonzero and has
norm at most $a$, contradicting $\firstmin(\NLat/C)>a$.  Hence $F\subseteq C$ for
every such $C$, and therefore $F\subseteq A$.
\end{proof}

\begin{theorem}[Packing filtration]\label{thm:packing-filtration}
Every nonzero normed lattice has a unique primitive flag
\eqref{eq:intro-flag} whose
blocks are packing-semistable and satisfy \eqref{eq:intro-profile}.
\end{theorem}

\begin{proof}
Lemma~\ref{lem:first-block} gives a nonzero semistable first block.  If it
is proper, the quotient has strictly larger first minimum.  Repeating the
construction in that quotient terminates because the rank decreases at
each step.  The inverse image of a primitive sublattice of a quotient is
primitive, because the final quotient is torsion-free.  Thus all stages form
a primitive flag, which proves existence.

For uniqueness, consider any flag with the required properties and let $F$
be its first block, of minimum $b_1$.  Repeated use of
Lemma~\ref{lem:extension-clearance} gives
$\firstmin(\NLat)\geq b_1$, while a shortest vector of $F$ gives the reverse
inequality.  Hence $b_1=\firstmin(\NLat)$.  Lemma~\ref{lem:first-block} shows
that $F$ is contained in the canonical first block $A$.

All later blocks have minimum strictly larger than $b_1$.  Another
application of Lemma~\ref{lem:extension-clearance} along the quotient flag
gives $\firstmin(\NLat/F)>b_1$; when $F=\NLat$ this follows from our convention for
the zero lattice.  Thus $F\in\mathscr K_{b_1}(\NLat)$, and the minimality of
$A$ gives $A\subseteq F$.  Therefore $A=F$.  Induction in $\NLat/A$ proves
uniqueness.
\end{proof}

We shall use the following equivalent description twice.

\begin{lemma}[First-block criterion]\label{lem:first-block-criterion}
A nonzero primitive sublattice $A$ of $\NLat$ is the first block if and only if
$A$ is packing-semistable and
\begin{equation}\label{eq:first-block-criterion}
  \firstmin(\NLat/A)>\firstmin(A).
\end{equation}
\end{lemma}

\begin{proof}
The forward implication is Lemma~\ref{lem:first-block}; if $A=\NLat$, then
$\firstmin(\NLat/A)=\firstmin(0)=+\infty>\firstmin(A)$ by convention.
Conversely, put
$a=\firstmin(A)$ and assume the two stated conditions.  Lemma
\ref{lem:extension-clearance}, together with a shortest vector of $A$,
gives $\firstmin(\NLat)=a$.  If $M\in\mathscr K_a(\NLat)$ and $A\nsubseteq M$,
then $A\cap M$ is primitive in $A$, and semistability gives a nonzero vector
of norm at most $a$ in $A/(A\cap M)$.  Its image in $\NLat/M$ is nonzero and
has norm at most $a$, a contradiction.  Hence every
$M\in\mathscr K_a(\NLat)$ contains $A$.  Since
$A\in\mathscr K_a(\NLat)$ by \eqref{eq:first-block-criterion}, it equals the
threshold kernel and is the first block.
\end{proof}

The record indices are recovered by examining the first block missed by a
quotient kernel. Recall the packing minima $p_j(\NLat)$ from
\eqref{eq:record-minimum}.

\begin{proposition}[Record indices]\label{prop:record-indices}
Let $((a_1,d_1),\ldots,(a_m,d_m))$ be the packing profile of $\NLat$, and put
\[
  s_i=d_i+\cdots+d_m,
  \qquad s_{m+1}=0.
\]
Then
\begin{equation}\label{eq:record-profile}
  p_j(\NLat)\leq a_i\quad(s_{i+1}<j\leq s_i),
  \qquad p_{s_i}(\NLat)=a_i.
\end{equation}
For each $i$, the only primitive kernel $A$ of a quotient of rank $s_i$
with $\firstmin(\NLat/A)=a_i$ is $A=\Lambda_{i-1}$.
Thus, when the indices are scanned as $n,n-1,\ldots,1$, the new strict
maxima occur at the pairs $(s_i,a_i)$.
\end{proposition}

\begin{proof}
Fix a primitive $A$ with $\rk(\NLat/A)=j$, and let $k$ be the first index for
which $\Lambda_k\nsubseteq A$.  Then $\Lambda_{k-1}\subseteq A$, and the
image of $G_k=\Lambda_k/\Lambda_{k-1}$ in $\NLat/A$ is the nonzero quotient
\[
  G_k/\bigl((A\cap\Lambda_k)/\Lambda_{k-1}\bigr).
\]
The sublattice $A\cap\Lambda_k$ is primitive in $\Lambda_k$, and its
quotient by $\Lambda_{k-1}$ is therefore primitive in $G_k$.
Semistability of $G_k$ supplies a nonzero vector of norm at most $a_k$ in
this quotient.  Its image in $\NLat/A$ has norm at most $a_k$, so
\begin{equation}\label{eq:first-missed-block}
  \firstmin(\NLat/A)\leq a_k.
\end{equation}

If $s_{i+1}<j$ and $k\geq i+1$, then $\Lambda_i\subseteq A$; hence $\NLat/A$
is a quotient of $\NLat/\Lambda_i$ and has rank at most $s_{i+1}$, a
contradiction.  Therefore $k\leq i$, and
\eqref{eq:first-missed-block} gives $\firstmin(\NLat/A)\leq a_i$.  Taking the
supremum proves the first assertion of \eqref{eq:record-profile}.  For
$j=s_i$, take $A=\Lambda_{i-1}$.  The quotient $\NLat/A$ has rank $s_i$, and
its first block is $G_i$; hence
$\firstmin(\NLat/A)=\firstmin(G_i)=a_i$, which proves equality.

Finally, suppose $\rk(\NLat/A)=s_i$ and $\firstmin(\NLat/A)=a_i$.
If $\Lambda_{i-1}\nsubseteq A$, the first missed block in
\eqref{eq:first-missed-block} has index $k<i$, which would give
$\firstmin(\NLat/A)\leq a_k<a_i$. Hence $\Lambda_{i-1}\subseteq A$.
Both primitive sublattices have rank $n-s_i$, so $A=\Lambda_{i-1}$.
\end{proof}

Together with Theorem~\ref{thm:packing-filtration}, this proves
Theorem~\ref{thm:intro-record-flag}.

\begin{remark}[Two planar profiles]\label{rem:planar-profiles}
Let $E=a\Z e_1\perp b\Z e_2$, where $0<a<b$ and $e_1,e_2$ are orthonormal.
Then $p_2(E)=a$, $p_1(E)=b$, and the flag has the two rank-one blocks
$a\Z e_1$ and $b\Z e_2$.
For the normalized hexagonal lattice
\[
  H=\Z(1,0)+\Z\left(\tfrac12,\tfrac{\sqrt3}{2}\right),
\]
one has $p_2(H)=1$ and $p_1(H)=\sqrt3/2<1$.
Indeed, quotienting a planar Euclidean lattice by a primitive vector $v$
gives a rank-one lattice of minimum $\det E/\lVert v\rVert$.
Maximizing this expression uses a shortest vector and proves both claims.
Thus $H$ has packing profile $((1,2))$: the scan $p_2(H),p_1(H)$ has the
single strict record $1$.
\end{remark}

The whole flag can be recovered from the threshold kernels, with the
strict inequality in \eqref{eq:threshold-family} determining the endpoints.

\begin{proposition}[Thresholds and quotients]\label{prop:threshold-structure}
For the flag \eqref{eq:intro-flag}, put $a_0=0$ and $a_{m+1}=+\infty$.
Then
\begin{equation}\label{eq:threshold-stages}
  \thresholdkernel_t(\NLat)=\Lambda_j
  \qquad(a_j\leq t<a_{j+1},\ 0\leq j\leq m).
\end{equation}
For all $s,t\geq0$, one has
\begin{equation}\label{eq:threshold-quotient}
  \thresholdkernel_s\bigl(\NLat/\thresholdkernel_t(\NLat)\bigr)
  =\thresholdkernel_{\max\{s,t\}}(\NLat)/\thresholdkernel_t(\NLat).
\end{equation}
\end{proposition}

\begin{proof}
The quotient $\NLat/\Lambda_j$ has first minimum $a_{j+1}$ when $j<m$;
for $j=m$ it is zero.  Thus $\Lambda_j\in\mathscr K_t(\NLat)$ and
$\thresholdkernel_t(\NLat)\subseteq\Lambda_j$.  For the reverse inclusion,
fix $C\in\mathscr K_t(\NLat)$.  Inductively suppose $\Lambda_{i-1}\subseteq C$
for some $i\leq j$.  If $\Lambda_i\nsubseteq C$, the nonzero quotient
$\Lambda_i/(\Lambda_i\cap C)$ is a quotient of the semistable block
$G_i$.  It therefore has a nonzero vector of norm at most $a_i\leq t$.
Its natural map to $\NLat/C$ is injective and has operator norm at most $1$,
contradicting $\firstmin(\NLat/C)>t$.  Hence $\Lambda_i\subseteq C$.
Induction gives $\Lambda_j\subseteq C$ for every such $C$, proving
\eqref{eq:threshold-stages}.

Put $A=\thresholdkernel_t(\NLat)$.  If $s<t$, then
$\firstmin(\NLat/A)>t>s$, so both sides of \eqref{eq:threshold-quotient} are
zero.  If $s\geq t$, monotonicity gives $A\subseteq\thresholdkernel_s(\NLat)$.
Primitive sublattices of $\NLat/A$ correspond to primitive sublattices
$C\subseteq \NLat$ containing $A$, and their further quotients are $\NLat/C$.
The least such $C$ with $\firstmin(\NLat/C)>s$ is
$\thresholdkernel_s(\NLat)$, which proves the formula.
\end{proof}

A lattice-preserving linear map $f:\NLat\to \NLat'$ means a linear map of the
ambient spaces with $f(\Lambda)\subseteq\Lambda'$.

\begin{proposition}[Bounded maps]\label{prop:threshold-naturality}
Let $f:\NLat\to \NLat'$ be lattice-preserving and satisfy
$\lVert f(x)\rVert_{\NLat'}\leq L\lVert x\rVert_{\NLat}$ for some $L>0$.
Then, for every $t\geq0$,
\begin{equation}\label{eq:threshold-naturality}
  f\bigl(\thresholdkernel_t(\NLat)\bigr)
  \subseteq\thresholdkernel_{Lt}(\NLat').
\end{equation}
\end{proposition}

\begin{proof}
Write $D=\thresholdkernel_{Lt}(\NLat')$ and
$C=\{x\in\Lambda:f(x)\in D\}$.  This is primitive, since $D$ is
primitive.  The induced map $\NLat/C\to \NLat'/D$ is injective on the quotient
lattices and has norm at most $L$.  If $\NLat/C\neq0$, then
\[
  \firstmin(\NLat/C)\geq L^{-1}\firstmin(\NLat'/D)>t.
\]
For $\NLat/C=0$ the same clearance holds by convention.
By minimality, $\thresholdkernel_t(\NLat)\subseteq C$.
\end{proof}

For example, for the $\ell^p$ direct sum of normed lattices, $1\leq p\leq
\infty$, both coordinate inclusions and projections have norm at most $1$.
Proposition~\ref{prop:threshold-naturality} therefore gives
\begin{equation}\label{eq:threshold-direct-sum}
  \thresholdkernel_t(\NLat\oplus_p \NLat')
  =\thresholdkernel_t(\NLat)\oplus\thresholdkernel_t(\NLat').
\end{equation}
This includes orthogonal sums of Euclidean lattices.

\begin{corollary}[Change of norm]\label{cor:threshold-stability}
Positive rescaling of the norm satisfies
$\thresholdkernel_t(c\NLat)=\thresholdkernel_{t/c}(\NLat)$ for $c>0$.
Suppose $\NLat$ and $\NLat'$ have the same ambient space and lattice, and
\[
  e^{-\varepsilon}\lVert x\rVert_{\NLat}\leq\lVert x\rVert_{\NLat'}
  \leq e^{\varepsilon}\lVert x\rVert_{\NLat}
  \qquad(x\in V),\qquad \varepsilon\geq0.
\]
Then, for every $t\geq0$,
\begin{equation}\label{eq:threshold-stability}
  \thresholdkernel_{e^{-\varepsilon}t}(\NLat)
  \subseteq\thresholdkernel_t(\NLat')
  \subseteq\thresholdkernel_{e^{\varepsilon}t}(\NLat).
\end{equation}
In particular, if $e^{2\varepsilon}a_j<a_{j+1}$ for some $1\leq j<m$, then
\begin{equation}\label{eq:threshold-gap}
  \thresholdkernel_t(\NLat')=\Lambda_j
  \qquad(e^{\varepsilon}a_j\leq t<e^{-\varepsilon}a_{j+1}).
\end{equation}
\end{corollary}

\begin{proof}
Rescaling multiplies every quotient minimum by $c$.  For
\eqref{eq:threshold-stability}, apply
Proposition~\ref{prop:threshold-naturality} to the identity map in each
direction.  In the interval of \eqref{eq:threshold-gap}, the outer kernels
in \eqref{eq:threshold-stability} both equal $\Lambda_j$ by
\eqref{eq:threshold-stages}.
\end{proof}

Under the perturbed norm, individual blocks may split further while the
sublattices separated by the stated gaps persist.

We now place the elementary construction in the degree-free
Harder--Narasimhan theory of Li \cite{Li2024}.

\begin{proposition}[Harder--Narasimhan interpretation]
\label{prop:HN-interpretation}
On the bounded lattice of primitive sublattices of $\NLat$, with intersection
as meet and saturation of the sum as join, set
\begin{equation}\label{eq:packing-slope}
  \mu_{\mathrm{pack}}(X/Y)=-\log\firstmin(X/Y)
\end{equation}
for every nonzero primitive subquotient, with values in $[-\infty,+\infty]$. This slope satisfies Li's strong slope inequality for comparable pairs. Li-semistability is exactly packing-semistability, and
\eqref{eq:intro-flag} is its Harder--Narasimhan filtration.
\end{proposition}

\begin{proof}
Consider $(Y_1,X_1)\leq(Y_2,X_2)$ in the componentwise order of \cite[Definition~4.7]{Li2024}, with $Y_i\subsetneq X_i$ and $Y_1=X_1\cap Y_2$. Since $X_1\subseteq X_2$ and $Y_1\subseteq Y_2$, the natural map $X_1/Y_1\to X_2/Y_2$ is injective on lattices and has operator
norm at most $1$.  Hence
\[
  \firstmin(X_2/Y_2)\leq\firstmin(X_1/Y_1),\qquad
  \mu_{\mathrm{pack}}(X_1/Y_1)
  \leq\mu_{\mathrm{pack}}(X_2/Y_2),
\]
as in the strong slope inequality of \cite[Definitions~4.3 and~4.8]{Li2024}. The target has a greatest element and admits arbitrary infima, as required in \cite[Assumption~5.1]{Li2024}. Here the minimal slope is
\begin{equation}\label{eq:packing-minimal-slope}
  \mu_{\min}(G)
  =-\log\sup_{H\subsetneq G}\firstmin(G/H),
\end{equation}
where $H$ is primitive and may be zero
\cite[Definition~5.2]{Li2024}.  If $G$ is packing-semistable, then
$\mu_{\min}(G)=-\log\firstmin(G)$, and every nonzero primitive $F\subseteq G$
satisfies
\[
  \mu_{\min}(F)\leq-\log\firstmin(F)
  \leq-\log\firstmin(G)=\mu_{\min}(G).
\]
This is Li's semistability condition \cite[Definition~5.6]{Li2024}.
Conversely, let $F$ be generated by a shortest vector of $G$. It is primitive of rank one, so Li's condition gives $-\log\firstmin(G)=\mu_{\min}(F)\leq\mu_{\min}(G)$. Taking $H=0$ in
\eqref{eq:packing-minimal-slope} gives the reverse inequality, proving
packing-semistability. On $G_i$ the minimal slope is $-\log a_i$, which decreases strictly with $i$ by \eqref{eq:intro-profile}. Rank bounds the length of every strict chain of primitive sublattices. Hence the two chain conditions in Li's filtration theorem hold \cite[Theorems~5.3 and~5.5]{Li2024}.
\end{proof}

The equivalent convex-payoff formulation of Chen and Jeannin
\cite[Theorem~1.1]{ChenJeannin2023} uses
$\nu(A,B)=-\log\firstmin(B/A)$.  Its convexity follows from the same quotient comparison, and its
Alice-first value is
$\inf_{Y\subseteq A\subsetneq X}(-\log\firstmin(X/A))=\mu_{\min}(X/Y)$:
the inner supremum over $A\subsetneq B\subseteq X$ is attained by $B=X$.
Thus it gives the same semistable blocks.

We finish with a product bound for quantities that admit estimates on a sublattice and its quotient. In Section~\ref{sec:polar-count} we apply this principle to the largest size of a lattice set of prescribed maximum diameter and to a normalized critical determinant.

Let $\mathscr D$ be a class of normed lattices containing $0$ and closed under primitive sublattices and quotients. Let $F$ be a positive functional on $\mathscr D$ with $F(0)=1$ and
\begin{equation}\label{eq:intro-extension}
  F(\NLat)\leq F(A)F(\NLat/A)
\end{equation}
for every $\NLat\in\mathscr D$ and primitive sublattice $A$. For $a>0$ and $d\geq1$, put
\begin{equation}\label{eq:intro-weight}
  W_F(a,d)=\sup\{F(G):G\in\mathscr D\text{ is packing-semistable},\
       \firstmin(G)=a,\ \rk G=d\}.
\end{equation}
We allow $+\infty$ and put $\sup\varnothing=0$.

\begin{proposition}[Semistable block transfer]\label{thm:main-transfer}
For every $\NLat\in\mathscr D$ with canonical blocks $G_i$ and profile \eqref{eq:intro-profile},
\begin{equation}\label{eq:intro-product}
  F(\NLat)\leq\prod_{i=1}^m F(G_i)\leq\prod_{i=1}^m W_F(a_i,d_i).
\end{equation}
For every pair $(a,d)$ realized by a semistable block in $\mathscr D$, the weight $W_F(a,d)$ is the least possible in a product bound of this form valid throughout $\mathscr D$.
\end{proposition}

\begin{proof}
Apply \eqref{eq:intro-extension} to $G_i\subseteq\NLat/\Lambda_{i-1}$, whose quotient is $\NLat/\Lambda_i$. Iterating from $i=1$ to $m$ gives the first inequality. The second follows from semistability of the blocks. For optimality, apply any proposed product bound to a semistable $G\in\mathscr D$ of rank $d$ and first minimum $a$. Its flag has only one block, so the weight at $(a,d)$ must be at least $F(G)$. Taking the supremum gives the claim.
\end{proof}

\section{The record envelope and duality}\label{sec:record-duality}

The record envelope has a minimax description on primitive sublattices.
Dualizing these sublattices gives a transference inequality at both ends
of every record interval. Throughout this section, $\NLat$ is a rank-$n$
normed lattice, and its canonical flag has the notation of
Theorem~\ref{thm:intro-record-flag}. Put
\[
 r_i=d_1+\cdots+d_i=n-s_{i+1},\qquad r_0=0,
 \qquad s_i=n-r_{i-1}.
\]
Recall that $\widehat p_j(\NLat)=\max_{j\leq q\leq n}p_q(\NLat)$ and
$M(F)=\max_{1\leq q\leq\rk F}p_q(F)$ for $F\neq0$, with $M(0)=0$.
The record identities \eqref{eq:intro-records} give
\begin{equation}\label{eq:record-envelope-profile}
 \widehat p_{n-k+1}(\NLat)=a_i
 \qquad(r_{i-1}<k\leq r_i).
\end{equation}

Starting with $A_0=0$, choose a shortest nonzero vector in
$\NLat/A_{\ell-1}$ and let $A_\ell$ be the inverse image of the rank-one
sublattice it generates. A shortest vector is primitive, so this produces a complete
primitive flag, which we call a \emph{shortest-quotient flag}. Write
\[
 q_\ell=\firstmin(\NLat/A_{\ell-1})
       =\firstmin(A_\ell/A_{\ell-1}).
\]
Here and below, sublattices carry restricted norms and their quotients
carry quotient norms. For nested sublattices, the norm on
$A_\ell/A_{\ell-1}$ is the restriction of the norm on
$\NLat/A_{\ell-1}$.

\begin{lemma}[Shortest-quotient refinement]\label{lem:shortest-quotient-refinement}
Every shortest-quotient flag refines the canonical flag. Moreover,
\begin{equation}\label{eq:shortest-running-maximum}
 A_{r_i}=\Lambda_i,\qquad
 \max_{1\leq\ell\leq k}q_\ell=\widehat p_{n-k+1}(\NLat)
 \quad(1\leq k\leq n).
\end{equation}
\end{lemma}

\begin{proof}
Suppose $\Lambda_{i-1}\subseteq A_{\ell-1}\subsetneq\Lambda_i$.
Semistability of $G_i$ gives
$\firstmin(\Lambda_i/A_{\ell-1})\leq a_i$. Every vector of
$\NLat/A_{\ell-1}$ outside this sublattice has a nonzero image in
$\NLat/\Lambda_i$, and hence has norm at least $a_{i+1}>a_i$; take
$a_{m+1}=+\infty$ for the last block. Thus every shortest choice stays
inside the current block until it is exhausted. At its first step,
$q_{r_{i-1}+1}=\firstmin(\NLat/\Lambda_{i-1})=a_i$, and throughout the block
$q_\ell\leq a_i$. Since the $a_i$ increase strictly,
\eqref{eq:record-envelope-profile} gives the running maximum.
\end{proof}

\begin{theorem}[Minimax for the record envelope]\label{thm:record-minimax}
For every rank-$n$ normed lattice $\NLat$ and $1\leq k\leq n$,
\begin{equation}\label{eq:record-minimax}
 \widehat p_{n-k+1}(\NLat)
 =\min_{\substack{A\subseteq\Lambda\ \mathrm{primitive}\\\rk A=k}}M(A).
\end{equation}
Every shortest-quotient flag attains these minima simultaneously at all
its prefixes. At $k=r_i$, the unique minimizer is $\Lambda_i$.
\end{theorem}

\begin{proof}
Fix $r_{i-1}<k\leq r_i$ and a primitive rank-$k$ sublattice $A$.
The primitive quotient $A/(A\cap\Lambda_{i-1})$ is nonzero, and its
natural injection into $\NLat/\Lambda_{i-1}$ has norm at most one.
Its first minimum is therefore at least $a_i$, giving $M(A)\geq a_i$.

For any complete primitive flag $0=C_0\subsetneq\cdots\subsetneq C_k=F$,
put $u_\ell=\firstmin(C_\ell/C_{\ell-1})$. Then
\begin{equation}\label{eq:flag-quotient-bound}
 M(F)\leq\max_{1\leq\ell\leq k}u_\ell.
\end{equation}
Indeed, given a proper primitive sublattice $H\subset F$, choose the
first $C_\ell$ outside $H$. The rank-one quotient
$C_\ell/C_{\ell-1}$ maps injectively and contractively into $F/H$,
so its generator gives $\firstmin(F/H)\leq u_\ell$.
Applying \eqref{eq:flag-quotient-bound} to a shortest-quotient prefix
$A_k$ and using Lemma~\ref{lem:shortest-quotient-refinement} gives
$M(A_k)\leq a_i$. This proves the minimum and simultaneous attainment.

If $i<m$ and $A\nsubseteq\Lambda_i$, the same injection argument with
$A/(A\cap\Lambda_i)$ gives $M(A)\geq a_{i+1}>a_i$.
Thus every minimizer lies in $\Lambda_i$. At $k=r_i$, primitivity and
equal rank give $A=\Lambda_i$; for $i=m$ the rank already gives this
conclusion.
\end{proof}

This proves Theorem~\ref{thm:intro-minimax}.

\begin{corollary}[Thresholds as maximal sublattices]
\label{cor:threshold-maximal}
For $t\geq0$, the threshold kernel $\thresholdkernel_t(\NLat)$ is the unique
largest primitive sublattice $A$ satisfying $M(A)\leq t$. In particular,
\begin{equation}\label{eq:threshold-rank-minimax}
 \begin{aligned}
 \rk\thresholdkernel_t(\NLat)
   &=\max\{\rk A:A\subseteq\Lambda\text{ primitive},\ M(A)\leq t\},\\
 \widehat p_{n-k+1}(\NLat)
   &=\min\{t\geq0:\rk\thresholdkernel_t(\NLat)\geq k\}
       \qquad(1\leq k\leq n).
 \end{aligned}
\end{equation}
\end{corollary}

\begin{proof}
By \eqref{eq:threshold-stages} and Theorem~\ref{thm:record-minimax},
$M(\thresholdkernel_t(\NLat))\leq t$. If a primitive $A$ is outside this
kernel, its nonzero primitive quotient
$A/(A\cap\thresholdkernel_t(\NLat))$ injects contractively into
$\NLat/\thresholdkernel_t(\NLat)$, whose first minimum is greater than $t$.
Thus $M(A)>t$. The rank formulas follow from
\eqref{eq:record-envelope-profile}.
\end{proof}

The threshold kernel can contain primitive sublattices with much larger
quotient minima. In the Euclidean square lattice $E=\Z^2$, one has
$\thresholdkernel_1(E)=E$, whereas the primitive line
$A=\Z(N,1)$ satisfies $M(A)=\sqrt{N^2+1}$ for every positive integer $N$.

We next identify the dual quantities. The dual lattice
$\NLat^*=(V^*,\Lambda^*,B^\circ)$ has norm
$\lVert v\rVert_{\NLat^*}=\max_{x\in B}|v(x)|$.
For a primitive $A\subseteq\Lambda$, let
$A^\perp=\{v\in\Lambda^*:v(A)=0\}$.
Restriction identifies $\NLat^*/A^\perp$ isometrically with $A^*$, where
$A$ has its restricted norm. Indeed, a basis of $A$ extends to a lattice
basis, so restriction maps $\Lambda^*$ onto $A^*$. The Hahn--Banach
extension theorem identifies the quotient norm with the dual norm on
$A^*$. Consequently,
\begin{equation}\label{eq:dual-section-comparison}
 p_j(A^*)\leq p_j(\NLat^*)\qquad(1\leq j\leq\rk A),
\end{equation}
since every primitive quotient of $A^*$ is a primitive quotient of $\NLat^*$.
For $A\neq0$, rank-one quotients of $A$ correspond to primitive covectors, and their
minima are reciprocal to the norms of these covectors. Hence
\begin{equation}\label{eq:dual-section-minimum}
 p_1(A)=\frac1{\firstmin(A^*)},\qquad
 p_k(\NLat^*)=
 \max_{\substack{A\subseteq\Lambda\ \mathrm{primitive}\\\rk A=k}}
       \firstmin(A^*).
\end{equation}
The second maximum runs over all rank-$k$ primitive quotients of $\NLat^*$
through their annihilators. Attainment follows from \eqref{eq:record-minimum} applied to $\NLat^*$. Thus
\begin{equation}\label{eq:polar-minimax}
 \frac1{p_k(\NLat^*)}
 =\min_{\substack{A\subseteq\Lambda\ \mathrm{primitive}\\\rk A=k}}p_1(A)
 \qquad(1\leq k\leq n).
\end{equation}

\begin{theorem}[Transference for the record envelope]
\label{thm:weak-transference}
For every rank-$n$ normed lattice $\NLat$,
\begin{equation}\label{eq:weak-transference}
 \widehat p_j(\NLat)\,p_{n-j+1}(\NLat^*)\geq1
 \qquad(1\leq j\leq n).
\end{equation}
\end{theorem}

\begin{proof}
For every nonzero primitive $A$, one has $p_1(A)\leq M(A)$.
Taking minima over rank $n-j+1$ sublattices and applying
\eqref{eq:polar-minimax} and \eqref{eq:record-minimax} proves the claim.
\end{proof}

\begin{corollary}[Orthogonality of threshold kernels]
\label{cor:threshold-orthogonality}
For $s,t\geq0$ with $st<1$,
\begin{equation}\label{eq:threshold-orthogonality}
 \langle\thresholdkernel_s(\NLat^*),\thresholdkernel_t(\NLat)\rangle=0.
\end{equation}
\end{corollary}

\begin{proof}
The cases $s=0$, $t=0$, or $\thresholdkernel_t(\NLat)=0$ are immediate.
Otherwise put $A=\thresholdkernel_t(\NLat)$. Corollary~\ref{cor:threshold-maximal}
and \eqref{eq:dual-section-minimum} give
$\firstmin(A^*)=1/p_1(A)\geq1/t>s$.
Restriction $\NLat^*\to A^*$ is a lattice-preserving contraction.
Proposition~\ref{prop:threshold-naturality} therefore maps
$\thresholdkernel_s(\NLat^*)$ into $\thresholdkernel_s(A^*)=0$.
\end{proof}

The condition $st<1$ is sharp: for $\NLat=\Z$ with its usual norm and
$s=t=1$, both threshold kernels equal $\Z$ and their pairing takes
the value $1$.

\begin{lemma}[A separated sublattice]\label{lem:separated-section}
Let $A\subseteq\Lambda$ be primitive of rank $r\geq1$. If
$p_1(A)\leq\firstmin(\NLat/A)$, then
\begin{equation}\label{eq:separated-section-transfer}
 p_{n-r+1}(\NLat)\,p_r(\NLat^*)\geq1.
\end{equation}
\end{lemma}

\begin{proof}
Let $H$ be primitive in $A$ with rank $r-1$. It is primitive in $\NLat$,
and $A/H$ carries the restriction of the norm on $\NLat/H$.
Lemma~\ref{lem:extension-clearance} applied to $A/H\subseteq \NLat/H$ gives
\[
 \min\{\firstmin(A/H),\firstmin(\NLat/A)\}
 \leq\firstmin(\NLat/H)\leq\firstmin(A/H).
\]
Since $\firstmin(A/H)\leq p_1(A)\leq\firstmin(\NLat/A)$, equality holds.
Taking the supremum over $H$ gives $p_{n-r+1}(\NLat)\geq p_1(A)$.
Equation~\eqref{eq:dual-section-minimum} gives
$p_r(\NLat^*)\geq\firstmin(A^*)=1/p_1(A)$.
\end{proof}

\begin{theorem}[Transference at record endpoints]
\label{thm:record-endpoint-transfer}
For a rank-$n$ normed lattice $\NLat$, one has
\begin{equation}\label{eq:record-endpoint-transfer}
 p_j(\NLat)\,p_{n-j+1}(\NLat^*)\geq1
\end{equation}
whenever $j=s_i$ or $j=s_{i+1}+1$, for $1\leq i\leq m$.
In particular, \eqref{eq:record-endpoint-transfer} holds for every
$1\leq j\leq n$ if all canonical blocks of $\NLat$, or all canonical
blocks of $\NLat^*$, have rank at most two.
\end{theorem}

\begin{proof}
At $j=s_i$, equation~\eqref{eq:intro-records} gives
$p_j(\NLat)=\widehat p_j(\NLat)$, so Theorem~\ref{thm:weak-transference} applies.
For the other endpoint take $A=\Lambda_i$. It has rank $r_i$ and
satisfies
\[
 p_1(A)\leq M(A)=a_i<a_{i+1}=\firstmin(\NLat/A),
\]
with the last quantity interpreted as $+\infty$ for $i=m$.
Lemma~\ref{lem:separated-section} applies at
$j=n-r_i+1=s_{i+1}+1$. Each record interval has length $d_i$; if
$d_i\leq2$, its endpoints cover every index in it.
Applying this conclusion to $\NLat^*$ and reversing indices gives the
assertion under the hypothesis on the dual blocks.
\end{proof}

At a fixed index $j$, pointwise transference in
\eqref{eq:record-endpoint-transfer} has the equivalent section form
\begin{equation}\label{eq:full-transference-section}
 \min_{\substack{A\subseteq\Lambda\ \mathrm{primitive}\\
                 \rk A=n-j+1}}p_1(A)\leq p_j(\NLat),
\end{equation}
by \eqref{eq:polar-minimax}. Thus it asks for a primitive section of
rank $n-j+1$ whose rank-one quotient minima are all at most
$p_j(\NLat)$. This is the section formulation of
\cite[Conjecture~2.2]{HenkSchymuraXue2021} in our normalization.

To state the indices supplied by the two filtrations together, put
\[
 \mathcal J(\NLat)=
 \bigcup_{i=1}^m\{s_{i+1}+1,s_i\}
 \ \cup\ \{1\leq j\leq n:p_j(\NLat)=\widehat p_j(\NLat)\}.
\]
Theorems~\ref{thm:weak-transference} and
\ref{thm:record-endpoint-transfer}, applied to $\NLat$ and $\NLat^*$,
prove pointwise transference at every index in
\begin{equation}\label{eq:covered-transference-indices}
 \mathcal J(\NLat)\cup
 \{n+1-k:k\in\mathcal J(\NLat^*)\}.
\end{equation}
The complementary indices lie strictly inside record intervals of length
at least three on both sides and satisfy
\[
 p_j(\NLat)<\widehat p_j(\NLat),\qquad
 p_{n-j+1}(\NLat^*)<\widehat p_{n-j+1}(\NLat^*).
\]

\subsection{A cyclic perturbation of the Euclidean ball}\label{subsec:cyclic}

For each $n\geq3$, V\'azquez Velasco \cite{VazquezVelasco2026} constructed a single body for which \eqref{eq:record-endpoint-transfer} fails at all $2\leq j\leq n-1$. We compute the packing minima on both sides of this example. At each index where pointwise transference fails, replacing either factor by its record envelope gives equality.

Write $U=B_2^n$ for the Euclidean unit ball in $\R^n$ and read the standard basis cyclically, with $e_{n+1}=e_1$. Following \cite{VazquezVelasco2026}, put
\[
 0<\delta\leq\frac1{2\sqrt n},\qquad
 s=1-\delta^2,\qquad A=1+\frac{\delta^2}{4},\qquad
 x_i=e_{i+1}+\delta e_i,
\]
\[
 B=\operatorname{conv}\bigl(sU\cup\{\pm A x_i:1\leq i\leq n\}\bigr),
 \qquad \NLat=(\R^n,\Z^n,B).
\]
The inclusions $sU\subset B\subset A\sqrt{1+\delta^2}\,U$ allow $B$ to be arbitrarily close to $U$. We identify the dual with $\R^n$ by the usual inner product.

The coordinate width of $B$ in each direction $e_i$ is $2A$. To find the corresponding width of $B^\circ$, we compute the radius of $B$ along a coordinate axis. Choose $\tau\in(0,\delta)$ so that
\begin{equation}\label{eq:cyclic-radius}
 s\sqrt{1+\tau^2}=A(1-\delta\tau)=:c.
\end{equation}
The left side increases strictly from $s$ and the middle expression decreases strictly from $A$. At $\tau=\delta$ their order reverses since $\sqrt{1+\delta^2}>A$. Thus $\tau$ exists and is unique, and
\[
 s<c<s\sqrt{1+\delta^2}<1,\qquad s<1/A.
\]

\begin{proposition}[Packing minima of the cyclic examples]\label{prop:cyclic-minima}
For the above lattice and its dual,
\begin{equation}\label{eq:cyclic-minima}
 \bigl(p_j(\NLat),p_j(\NLat^*)\bigr)=
 \begin{cases}
   (1/A,c),&1\leq j<n,\\
   (1/c,A),&j=n.
 \end{cases}
\end{equation}
For $j<n$, the maximizing primitive kernels on either side are exactly the subgroups generated by $n-j$ distinct coordinate vectors. Both lattices are packing-semistable. For $2\leq j\leq n-1$,
\begin{equation}\label{eq:cyclic-transfer}
 \begin{aligned}
 p_j(\NLat)p_{n-j+1}(\NLat^*)&=c/A<1,\\
 \widehat p_j(\NLat)p_{n-j+1}(\NLat^*)
 &=p_j(\NLat)\widehat p_{n-j+1}(\NLat^*)=1.
 \end{aligned}
\end{equation}
\end{proposition}

\begin{proof}
We first determine the intercept of $B$ on the $e_{i+1}$-axis. Put $y_i=e_{i+1}-\tau e_i$. The maximum of $\langle y_i,\cdot\rangle$ over $sU$ is $c$, attained at $v_i=sy_i/\lVert y_i\rVert_2$. The same functional takes the value $c$ at $A x_i$. For $k\ne i$, the two cyclic pairs of coordinates share at most one index since $n\geq3$. Hence
\[
 A|\langle y_i,x_k\rangle|\leq A\delta<A(1-\delta\tau)=c.
\]
Thus $y_i/c\in B^\circ$ by \eqref{eq:cyclic-radius}. The segment $[v_i,A x_i]$ lies in the supporting hyperplane $\langle y_i,z\rangle=c$. Its endpoints have $i$th coordinates of opposite signs and both lie in $\operatorname{span}\{e_i,e_{i+1}\}$. The segment therefore meets the $e_{i+1}$-axis at $c e_{i+1}$. Since $c e_{i+1}\in B$ and $y_i/c\in B^\circ$ pair to one, this is the intercept. The generators of $B$ and the points $\pm c e_i\in B$ give, respectively,
\begin{equation}\label{eq:cyclic-boxes}
 B\subseteq[-A,A]^n,\qquad B^\circ\subseteq[-1/c,1/c]^n.
\end{equation}

Fix $1\leq j<n$ and project orthogonally along an $(n-j)$-dimensional lattice subspace $W$, writing $\pi$ for the projection. We distinguish the same two cases as in \cite{VazquezVelasco2026}.

If $W$ is a coordinate subspace, there is an $i$ with $e_i\in W$ and $e_{i+1}\notin W$, since the cycle leaves every nonempty proper subset of its indices. Then
\[
 \pi(A x_i)=A e_{i+1},\qquad \pi(y_i/c)=e_{i+1}/c.
\]
This gives upper bounds $1/A$ and $c$ for the projected first minima. Every nonzero vector of $\pi\Z^n$ has a coordinate of absolute value at least one, so the projected boxes in \eqref{eq:cyclic-boxes} give the reverse bounds.

If $W$ is not a coordinate subspace, at most $n-j-1$ basis vectors lie in $W$. Thus at least $j+1$ of the vectors $\pi e_i$ are nonzero. Since $\sum_i\|\pi e_i\|_2^2=\operatorname{tr}\pi=j$, one of the nonzero vectors has length at most $\sqrt{j/(j+1)}$. Both $B$ and $B^\circ$ contain $sU$, as $sA\sqrt{1+\delta^2}<s(1+\delta^2)<1$. Thus both projected first minima are at most
\[
 \frac1s\sqrt{\frac{j}{j+1}}\leq\frac{\sqrt{1-1/n}}s<s<\min\{1/A,c\},
\]
where $s^2\geq1-1/(2n)>\sqrt{1-1/n}$. Thus precisely the coordinate kernels maximize both projected minima for $j<n$.

Finally \eqref{eq:dual-section-minimum} gives $p_n(\NLat)=1/p_1(\NLat^*)=1/c$ and $p_n(\NLat^*)=1/p_1(\NLat)=A$. On each side the last entry is strictly larger than all earlier entries. Hence each flag consists of one block, and its record envelope is constant. Substitution gives \eqref{eq:cyclic-transfer}.
\end{proof}

The two profiles are $((1/c,n))$ and $((A,n))$, respectively. In particular, $n$ is the only record index on either side. At each $j<n$ there are $\binom nj$ maximizing kernels, so the uniqueness in Theorem~\ref{thm:intro-record-flag} can fail at every nonrecord index. Moreover, \eqref{eq:covered-transference-indices} gives exactly $\{1,n\}$, the two indices at which pointwise transference holds.

To express the result in the normalization of \cite[Conjecture~2.2]{HenkSchymuraXue2021}, take $K=B$ and $D=K-K=2B$. Then $B_K=B$ and $D^\circ-D^\circ=B^\circ$, so
\[
 \rho_j(K,\Z^n)\rho_{n-j+1}(D^\circ,\Z^n)
 =\tfrac12 p_j(\NLat)p_{n-j+1}(\NLat^*)
 =\begin{cases}
 1/2,&j=1,n,\\
 c/(2A),&2\leq j\leq n-1.
 \end{cases}
\]
Thus every interior product is strictly less than $1/2$. Section~\ref{sec:product-comparisons} compares the counting and volume bounds for the same body.

\subsection{Covering radius and adapted bases}
\label{subsec:packing-additive}

Write
\[
 \mu(\NLat)=\sup_{x\in V}\inf_{z\in\Lambda}\lVert x-z\rVert
\]
for the covering radius, and let $\lambda_k(\NLat)$ be the least radius
of a ball centered at the origin containing $k$ linearly independent
lattice vectors. The following estimates express the usual lifting
argument in terms of packing minima. The quotient-norm basis estimate
is the one used by Kaib and Ritter
\cite[equation~(5), proof of Theorem~5]{KaibRitter}; the covering-radius
argument below gives a direct construction adapted to any
shortest-quotient flag.

\begin{proposition}[Additive bounds]\label{prop:packing-additive}
Every shortest-quotient flag admits an adapted lattice basis
$z_1,\ldots,z_n$ satisfying
\begin{equation}\label{eq:adapted-basis-bound}
 \lVert z_\ell\rVert\leq q_\ell+\frac12\sum_{h<\ell}q_h
 \qquad(1\leq\ell\leq n).
\end{equation}
Moreover,
\begin{equation}\label{eq:packing-covering-radius}
 \mu(\NLat)\leq\frac12\sum_{j=1}^n p_j(\NLat),
\end{equation}
and, for $1\leq k\leq n$,
\begin{align}
 \lambda_k(\NLat)
 &\leq\max_{1\leq\ell\leq k}
 \left(p_{n-\ell+1}(\NLat)
       +\frac12\sum_{h<\ell}p_{n-h+1}(\NLat)\right)
       \label{eq:packing-ordered-additive}\\
 &\leq\frac12\left(\sum_{j=n-k+1}^n p_j(\NLat)
                    +\widehat p_{n-k+1}(\NLat)\right).
       \label{eq:packing-additive}
\end{align}
\end{proposition}

\begin{proof}
For a primitive sublattice $A$ of a normed lattice $F$, choose a nearest
lattice point in $F/A$, lift the resulting difference with its quotient
norm, and correct the remaining component in $\spanR A$. This gives
$\mu(F)\leq\mu(A)+\mu(F/A)$. A rank-one lattice of first minimum $q$
has covering radius $q/2$, so
\[
 \mu(A_\ell)\leq\frac12\sum_{h\leq\ell}q_h.
\]
Choose a real representative of norm $q_\ell$ for the shortest quotient
generator of $A_\ell/A_{\ell-1}$. It differs from any lattice lift by a
vector in $\spanR A_{\ell-1}$. Correcting this vector by a nearest point
of $A_{\ell-1}$ gives a lattice lift of norm at most
$q_\ell+\mu(A_{\ell-1})$, proving \eqref{eq:adapted-basis-bound}.
These lifts form an adapted basis because they generate the successive
rank-one quotients.

Each $\NLat/A_{\ell-1}$ is a rank-$(n-\ell+1)$ primitive quotient, so
$q_\ell\leq p_{n-\ell+1}(\NLat)$. This proves
\eqref{eq:packing-covering-radius}; applying the basis bound to its first
$k$ vectors gives \eqref{eq:packing-ordered-additive}. Finally, each term
inside the maximum is at most one half of the full suffix sum plus
one half of its largest entry, giving \eqref{eq:packing-additive}.
\end{proof}

\section{Euclidean transference and determinant filtrations}
\label{sec:euclidean-comparison}

We now specialize the general normed lattice $\NLat$ to a Euclidean
lattice $E$. Its inner product supplies compatible covolumes on all
subspaces and quotients. Minimum sublattice covolumes give transference
at every packing index and connect the packing flag to the classical
determinant Harder--Narasimhan filtration. Throughout the first two
subsections, all norms come from inner products and all covolumes use the
induced Euclidean measures. The final subsection returns to arbitrary
norms by comparison with an ellipsoid.

\subsection{Minimum covolumes and packing transference}

For a rank-$n$ Euclidean lattice $E$, put
\[
  \eta_r(E)=
  \min_{\substack{F\subseteq E\ \mathrm{primitive}\\\rk F=r}}\det F
  \quad(1\leq r\leq n),
  \qquad \eta_0(E)=1.
\]
These minima are attained: a basis wedge of $F$ belongs to the discrete
lattice $\bigwedge^r\Lambda$ and has Euclidean norm $\det F$, so only finitely
many such wedges have bounded norm. In particular,
$\eta_1(E)=\firstmin(E)$ and $\eta_n(E)=\det E$.

\begin{lemma}\label{lem:euclidean-covolumes}
For every rank-$n$ Euclidean lattice $E$,
\begin{align}
  p_{n-r}(E)&\geq\frac{\eta_{r+1}(E)}{\eta_r(E)}
       &&(0\leq r<n),\label{eq:euclidean-covolume-ratio}\\
  \eta_s(E^*)&=\frac{\eta_{n-s}(E)}{\det E}
       &&(0\leq s\leq n).\label{eq:euclidean-covolume-dual}
\end{align}
\end{lemma}

\begin{proof}
Choose a primitive rank-$r$ subgroup $F$ with $\det F=\eta_r(E)$.
A shortest nonzero vector of $E/F$ is primitive. Its rank-one span
lifts to a primitive rank-$(r+1)$ subgroup $A$ of $E$. Orthogonal
projection gives
\[
  \eta_{r+1}(E)\leq\det A
  =\det F\,\firstmin(E/F)
  \leq\eta_r(E)p_{n-r}(E),
\]
which also covers $r=0$.

For the dual identity, the annihilator $F^\perp\subseteq E^*$ is
isometric to $(E/F)^*$. Hence
\[
  \det(F^\perp)=\frac1{\det(E/F)}=\frac{\det F}{\det E}.
\]
Annihilators give a bijection between complementary-rank primitive
subgroups, so taking minima proves
\eqref{eq:euclidean-covolume-dual}. This covolume identity and bijection
are also recorded in
\cite[Discussion~7.1]{Grayson1984}.
\end{proof}

For primitive sublattices $F\subset A$ of consecutive ranks, the quotient length is $\det A/\det F$. This is the Euclidean input in the following comparison, which also appears in the final argument of V\'azquez Velasco \cite{VazquezVelasco2026}.

\begin{theorem}[Euclidean packing transference]
\label{thm:euclidean-transference}
For every Euclidean lattice $E$ of rank $n$ and every $1\leq j\leq n$,
\begin{equation}\label{eq:euclidean-transference-sandwich}
  \frac1{p_{n-j+1}(E^*)}
  \leq\frac{\eta_{n-j+1}(E)}{\eta_{n-j}(E)}
  \leq p_j(E).
\end{equation}
In particular,
\begin{equation}\label{eq:euclidean-transference}
  p_j(E)p_{n-j+1}(E^*)\geq1.
\end{equation}
The constant is sharp in every dimension and at every index.
\end{theorem}

\begin{proof}
The right inequality in \eqref{eq:euclidean-transference-sandwich}
is \eqref{eq:euclidean-covolume-ratio} with $r=n-j$. Applying the same
bound to $E^*$ with $r=j-1$ gives
\[
  p_{n-j+1}(E^*)\geq\frac{\eta_j(E^*)}{\eta_{j-1}(E^*)}
  =\frac{\eta_{n-j}(E)}{\eta_{n-j+1}(E)},
\]
where the equality uses \eqref{eq:euclidean-covolume-dual}.
For the orthogonal lattice $E=\bigoplus_{i=1}^n a_i\Z$ with
$0<a_1\leq\cdots\leq a_n$, one has $p_j(E)=a_{n-j+1}$:
the coordinate quotient gives the lower bound, and the first $n-j+1$
basis vectors give the upper bound in every rank-$j$ quotient.
The dual lengths are the reciprocals, so equality holds at every index.
\end{proof}

Equation~\eqref{eq:euclidean-transference} proves
Theorem~\ref{thm:intro-euclidean-transference}.
Every ellipsoidal norm is Euclidean for a suitable inner product.
For a convex body $K$, put $D=K-K$. If $D$ is an ellipsoid, then
$\NLat_K$ is Euclidean, and the normalization
$p_j(\NLat_K)=2\rho_j(K,\Lambda)$ and
$p_j(\NLat_K^*)=\rho_j(D^\circ,\Lambda^*)$ therefore gives
\[
  \rho_j(K,\Lambda)\rho_{n-j+1}(D^\circ,\Lambda^*)\geq\frac12
  \qquad(1\leq j\leq n).
\]
This is the ellipsoidal case of
\cite[Conjecture~2.2]{HenkSchymuraXue2021}.

\begin{corollary}[Consecutive products]\label{cor:euclidean-products}
For a rank-$n$ Euclidean lattice $E$ and $1\leq a\leq b\leq n$,
\[
  \prod_{j=a}^b p_j(E)
  \geq\frac{\eta_{n-a+1}(E)}{\eta_{n-b}(E)}.
\]
In particular,
\begin{equation}\label{eq:euclidean-determinant-bound}
  \det E\leq\prod_{j=1}^n p_j(E)\leq M(E)^n.
\end{equation}
\end{corollary}

\begin{proof}
Multiply \eqref{eq:euclidean-covolume-ratio} at the corresponding
ranks; the covolume ratios telescope. The last inequality is the
definition of $M(E)$.
\end{proof}

\begin{proposition}[Equality in the determinant product]
\label{prop:euclidean-product-equality}
For a Euclidean lattice $E$ of rank $n$, the following are equivalent:
\begin{enumerate}
 \item $\det E=\prod_{j=1}^n p_j(E)$;
 \item $p_{n-r}(E)=\eta_{r+1}(E)/\eta_r(E)$ for every $0\leq r<n$;
 \item one shortest-quotient flag satisfies
       $q_\ell=p_{n-\ell+1}(E)$ for every $1\leq\ell\leq n$;
 \item every shortest-quotient flag satisfies these equalities.
\end{enumerate}
Under these conditions, every shortest-quotient flag has
$\det A_r=\eta_r(E)$ at every rank.
\end{proposition}

\begin{proof}
The positive ratios in \eqref{eq:euclidean-covolume-ratio} multiply to
$\det E$, so equality of the products is equivalent to equality in every
factor. For any shortest-quotient flag, Euclidean covolume
multiplicativity gives
\[
 \det E=\prod_{\ell=1}^n q_\ell,\qquad
 q_\ell\leq p_{n-\ell+1}(E).
\]
Thus equality in the determinant product forces equality at every step
of every such flag, and one flag with these equalities already gives
equality of the products. Combining the stepwise equalities with the
covolume ratios yields $\det A_r=\eta_r(E)$ by induction on $r$.
\end{proof}

More locally, equality in \eqref{eq:euclidean-covolume-ratio} at rank $r$
implies that every subgroup attaining $\eta_r(E)$ extends along each
shortest quotient vector to one attaining $\eta_{r+1}(E)$: all terms in
the proof of Lemma~\ref{lem:euclidean-covolumes} then agree.

\begin{remark}[Minimum-covolume prefixes and the dual flag]
\label{rem:hexagonal-product}
Let
\[
 H=\Z(1,0)+\Z\left(\tfrac12,\tfrac{\sqrt3}{2}\right),
 \qquad \delta=\det H=\frac{\sqrt3}{2}.
\]
For $b\geq1$, put $E=H\perp b\Z$.
The dual $H^*$ is a rotated copy of $(2/\sqrt3)H$, so
$\firstmin(H)=1$ and $\firstmin(H^*)=2/\sqrt3$. In increasing index order,
\begin{equation}\label{eq:hexagonal-product-minima}
 \begin{aligned}
 (p_1(E),p_2(E),p_3(E))&=(b,1,1),\\
 (p_1(E^*),p_2(E^*),p_3(E^*))&=(1,2/\sqrt3,1/b).
 \end{aligned}
\end{equation}
Indeed, $\firstmin(E)=1$ and $\firstmin(E^*)=1/b$, and
\eqref{eq:dual-section-minimum} determines both rank-one packing minima.
Quotienting by the orthogonal line gives $p_2(E)\geq1$ and
$p_2(E^*)\geq2/\sqrt3$. For the reverse bounds, every rank-two quotient
of $E$ has a nonzero image of one of two independent unit vectors in $H$.
Similarly, a shortest vector in $H^*$ and the vector of length $1/b$
in the orthogonal line are independent and have lengths at most
$2/\sqrt3$. One of them survives in every rank-two quotient of $E^*$.
This proves \eqref{eq:hexagonal-product-minima}. In particular,
\[
 \det E=\delta b<b=\prod_jp_j(E),\qquad
 \prod_jp_j(E)p_j(E^*)=\frac2{\sqrt3}>1.
\]

For $b=1$, all packing minima of $E$ equal its first minimum, so $E$ is
packing-semistable. The dual has the two canonical blocks
$\Z$ and $H^*$, with ranks $1,2$ and first minima $1,2/\sqrt3$.
To verify this flag directly, every rank-one quotient of $H$ has length
$\delta/\lVert v\rVert\leq\delta$ for some primitive $v\in H$.
Hence $H$, and therefore its similar lattice $H^*$, is
packing-semistable. Lemma~\ref{lem:first-block-criterion} now applies to
$\Z\subset E^*$.

For $b>1$, every shortest vector of $E$ lies in $H$ and has length $1$.
After quotienting by its primitive span, the two orthogonal quotient
lengths are $\delta$ and $b$; hence every shortest-quotient flag has
$A_2=H$. Its prefixes realize
\[
 (\eta_0(E),\eta_1(E),\eta_2(E),\eta_3(E))=(1,1,\delta,\delta b).
\]
For $\eta_2(E)=\delta$, one may also use
\eqref{eq:euclidean-covolume-dual} and $\firstmin(E^*)=1/b$.
Thus all shortest-quotient prefixes can have minimum covolume while the
determinant product is strict. Equality additionally requires their
quotient minima to maximize over all kernels of the same rank.
\end{remark}

\subsection{Comparison with the determinant filtration}

The Euclidean covolume used above has compatible restriction and quotient
measures. For a general unit ball $B$, normalization by its volume also
records the shape of sections and projections. Indeed, put
$\mathcal V(\NLat)=\det\Lambda/\vol_n(B)$. For a primitive rank-$d$ sublattice
$A$, with $W=\spanR A$ and quotient map $q:V\to V/W$, compatible Haar
measures give
\begin{equation}\label{eq:normed-volume-shape}
 \begin{aligned}
 \mathcal V(\NLat)&=c(B,A)\mathcal V(A)\mathcal V(\NLat/A),\\
 c(B,A)&=\frac{\vol_d(B\cap W)\vol_{n-d}(qB)}{\vol_n(B)},
 \qquad 1\leq c(B,A)\leq\binom nd.
 \end{aligned}
\end{equation}
The central section has maximal volume among its translates, by
symmetry and Brunn--Minkowski; integration over $qB$ gives the lower
bound. The upper bound is the Rogers--Shephard section--projection
inequality \cite[Theorem~1]{RogersShephard1958}. This formula separates
the norm-dependent volume normalization from the compatible Euclidean
covolumes used in the determinant filtration.

For a nonzero Euclidean lattice $G$, write $b(G)=(\det G)^{1/\rk G}$.
It is \emph{determinant-semistable} if $b(A)\geq b(G)$ for every
nonzero primitive subgroup $A\subseteq G$. By covolume multiplicativity,
this is equivalent to $b(Q)\leq b(G)$ for every nonzero primitive
quotient $Q$ of $G$. The determinant Harder--Narasimhan filtration is
\[
  0=F_0\subsetneq F_1\subsetneq\cdots\subsetneq F_h=E,
  \qquad H_i=F_i/F_{i-1},
\]
with determinant-semistable blocks and strictly increasing lengths
$b_i=b(H_i)$; see
\cite[Theorem~1.18, Definition~1.20, and Corollary~1.30]{Grayson1984}.
The additive length slopes are $\log b_i$; arithmetic degree slopes
use their negatives. Put $e_i=\rk H_i$, $R_i=e_1+\cdots+e_i$,
$R_0=0$, and define
\[
  D_t(E)=F_i\quad(b_i\leq t<b_{i+1}),
  \qquad b_0=0,\quad b_{h+1}=+\infty.
\]
Repeating each $\log b_i$ with multiplicity $e_i$ gives the slopes of
the lower convex envelope of the points $(r,\log\eta_r(E))$; see
\cite[Discussion~1.16 and Definition~1.19]{Grayson1984}.
Thus the consecutive ratios in \eqref{eq:euclidean-covolume-ratio}
describe the covolume data before this convexification.

Let
\[
  \gamma_d=\sup_{\rk L=d}
      \frac{\firstmin(L)^2}{(\det L)^{2/d}},
  \qquad
  \Gamma_d=\max_{1\leq q\leq d}\sqrt{\gamma_q},
\]
where $L$ ranges over Euclidean lattices. Thus $\gamma_d$ is the
Hermite constant; $\lambda_k(E)$ denotes the successive minimum defined
in Section~\ref{subsec:packing-additive}.

\begin{theorem}[Comparison of thresholds]\label{thm:hn-comparison}
For every Euclidean lattice $E$ of rank $n$ and every $t>0$,
\begin{equation}\label{eq:hn-threshold-comparison}
  \thresholdkernel_t(E)\subseteq D_t(E)
  \subseteq\thresholdkernel_{\Gamma_n t}(E).
\end{equation}
More precisely,
\begin{equation}\label{eq:hn-block-comparison}
  M(F_i)\leq\max_{1\leq a\leq i}\Gamma_{e_a}b_a
  \qquad(1\leq i\leq h).
\end{equation}
Consequently, for $R_{i-1}<k\leq R_i$,
\begin{equation}\label{eq:hn-record-comparison}
  b_i\leq\widehat p_{n-k+1}(E)
  \leq\min\left\{\lambda_k(E),\,
                  \max_{1\leq a\leq i}\Gamma_{e_a}b_a\right\}.
\end{equation}
\end{theorem}

\begin{proof}
We first use semistability to bound sections of a Euclidean lattice
$G$ whose determinant block lengths are all greater than $t$.
Intersect a nonzero primitive subgroup $I$ with its determinant flag.
Each nonzero resulting quotient maps injectively and contractively into
the corresponding semistable block. Its image has finite index in its
saturation. Semistability therefore bounds its covolume below by the
corresponding block length raised to its rank. Multiplying over the
flag gives
\begin{equation}\label{eq:hn-section-clearance}
  \det I>t^{\rk I}.
\end{equation}

Set $A=\thresholdkernel_t(E)$ and $D=D_t(E)$. If $A\nsubseteq D$,
the nonzero quotient $Q=A/(A\cap D)$ maps injectively and contractively
into $E/D$. Let $I$ be its image and $\overline I$ its saturation.
All determinant block lengths of $E/D$ exceed $t$, so
\eqref{eq:hn-section-clearance} yields
\[
  \det Q\geq\det I
  =[\overline I:I]\det\overline I>t^{\rk Q}.
\]
On the other hand, Corollary~\ref{cor:threshold-maximal} gives
$M(A)\leq t$. Transitivity of quotient norms gives $M(Q)\leq M(A)$,
and \eqref{eq:euclidean-determinant-bound} implies
$\det Q\leq M(Q)^{\rk Q}\leq t^{\rk Q}$. This contradiction proves
the first inclusion in \eqref{eq:hn-threshold-comparison}.

For \eqref{eq:hn-block-comparison}, take a nonzero primitive quotient
$F_i/N$, and let $a$ be the first index with $F_a\nsubseteq N$.
Then $F_{a-1}\subseteq N$ and
$C=(N\cap F_a)/F_{a-1}$ is primitive in $H_a$. The nonzero quotient
$H_a/C$ maps injectively and contractively into $F_i/N$.
Semistability gives $b(H_a/C)\leq b_a$. If $q=\rk(H_a/C)$, then
\[
  \firstmin(F_i/N)\leq\firstmin(H_a/C)
  \leq\sqrt{\gamma_q}\,b_a\leq\Gamma_{e_a}b_a.
\]
Taking all primitive quotients proves \eqref{eq:hn-block-comparison}.
If $D_t=F_i\ne0$, this bound gives $M(D_t)\leq\Gamma_n t$.
Corollary~\ref{cor:threshold-maximal} now yields the second inclusion;
the case $D_t=0$ is immediate.

The rank characterization in Corollary~\ref{cor:threshold-maximal}
gives the lower bound in \eqref{eq:hn-record-comparison} from the first
inclusion. Since $F_i$ has rank at least $k$ and lies in
$\thresholdkernel_{M(F_i)}(E)$, it also gives the block upper bound.
Finally, projecting $n-j+1$ independent short vectors gives
$p_j(E)\leq\lambda_{n-j+1}(E)$; taking the suffix maximum proves
$\widehat p_{n-k+1}(E)\leq\lambda_k(E)$.
\end{proof}

\begin{corollary}[Rank-one determinant blocks]
\label{cor:rank-one-hn}
If every determinant Harder--Narasimhan block of a Euclidean lattice $E$
has rank one, its determinant and packing flags coincide, with the same
length parameters. Writing the determinant lengths as
$b_1<\cdots<b_n$, one has
\[
  p_j(E)=b_{n-j+1},\qquad
  p_j(E)p_{n-j+1}(E^*)=1\quad(1\leq j\leq n).
\]
\end{corollary}

\begin{proof}
Since $\Gamma_1=1$, \eqref{eq:hn-block-comparison} and
Corollary~\ref{cor:threshold-maximal} give
$D_t(E)\subseteq\thresholdkernel_t(E)$. Theorem~\ref{thm:hn-comparison}
gives equality at every threshold. All packing blocks then have rank
one, so every packing index is a record index. By
\eqref{eq:euclidean-covolume-dual}, the determinant lengths of $E^*$
are the reciprocals in reverse order. Applying the same argument to
$E^*$ proves the second assertion.
\end{proof}

\begin{remark}[Different flags]
\label{rem:determinant-comparison}
Let $H$ and $\delta$ be as in Remark~\ref{rem:hexagonal-product},
choose $\sqrt\delta<c<1$, and put $E=H\perp c\Z$.
Then
\[
  (\eta_0(E),\eta_1(E),\eta_2(E),\eta_3(E))=(1,c,\delta,\delta c).
\]
For the rank-two minimum, $H$ realizes $\delta$. Every other primitive
rank-two subgroup intersects $H$ in a line of length at least $1$;
its remaining quotient vector has vertical component of absolute value
at least $c$. Its covolume is therefore at least $c>\delta$.
The resulting parameters are
\[
  \begin{array}{c|c}
    \text{consecutive covolume ratios}&(c,\delta/c,c)\\
    \text{determinant HN lengths}&(\sqrt\delta,\sqrt\delta,c)\\
    \text{packing record lengths}&(c,1,1).
  \end{array}
\]
Indeed, every primitive vector $v\in H$ has length at least
$1>\sqrt\delta$, and
$\firstmin(H/\Z v)=\delta/\lVert v\rVert\leq\delta<1$.
Thus $H$ is semistable for both notions. The two flags are
\[
  0\subset c\Z\subset E\quad\text{(packing)},
  \qquad 0\subset H\subset E\quad\text{(determinant)}.
\]
Their first nonzero stages are transverse. For
$\sqrt\delta\leq t<c$, the packing and determinant thresholds are
$0$ and $H$; for $c\leq t<1$, they are $c\Z$ and $E$.
\end{remark}

\subsection{Ellipsoidal approximation}

Here $\NLat$ again denotes a lattice with an arbitrary norm, while $E_Q$
denotes the Euclidean lattice obtained by using an ellipsoid $Q$ as unit
ball on the same underlying lattice.

For an origin-symmetric norm ball $B$, let
\[
  d_{\mathrm{ell}}(B)=
  \inf\{\beta/\alpha:0<\alpha\leq\beta,\
       \alpha Q\subseteq B\subseteq\beta Q,\
       Q\text{ a centered ellipsoid}\}.
\]
This is the Banach--Mazur distance from $B$ to a Euclidean ball.

\begin{corollary}\label{cor:ellipsoid-transference}
For every normed lattice $\NLat=(V,\Lambda,B)$ of rank $n$,
\[
  p_j(\NLat)p_{n-j+1}(\NLat^*)\geq\frac1{d_{\mathrm{ell}}(B)}
  \qquad(1\leq j\leq n).
\]
\end{corollary}

\begin{proof}
Fix $\alpha Q\subseteq B\subseteq\beta Q$ and write
$E_Q=(V,\Lambda,Q)$. Monotonicity and homogeneity of quotient minima,
together with $B^\circ\subseteq\alpha^{-1}Q^\circ$, give
\[
  p_j(\NLat)\geq\beta^{-1}p_j(E_Q),\qquad
  p_{n-j+1}(\NLat^*)\geq\alpha p_{n-j+1}(E_Q^*).
\]
Theorem~\ref{thm:euclidean-transference} bounds the product below by
$\alpha/\beta$. Taking the supremum over these comparisons proves the
claim.
\end{proof}

Since $d_{\mathrm{ell}}(D/2)=d_{\mathrm{ell}}(D)$, the corresponding
statement for a convex body $K$, with $D=K-K$, is
\[
  \rho_j(K,\Lambda)\rho_{n-j+1}(D^\circ,\Lambda^*)
  \geq\frac1{2d_{\mathrm{ell}}(D)}
  \qquad(1\leq j\leq n).
\]

\section{Lattice-point and volume products}\label{sec:products}

\subsection{Dilations along a primitive flag}\label{sec:flag-dilations}

The two products in Theorem~\ref{thm:intro-classical-products} arise from a single construction. Dilating groups of basis vectors by positive real numbers gives a lattice of prescribed separation. Integral dilations give a sublattice, so that its index also counts residue classes.

In their lattice-point bounds in terms of successive minima, Henk \cite[proof of Theorem~1.5]{Henk2002} and Malikiosis \cite[Theorem~3.1.1]{Malikiosis2012} use the last nonzero coordinate of a vector in a diagonally scaled sublattice. A divisibility chain allows them to factor out the corresponding integer from all preceding coordinates. Here we pass to the quotient by the preceding blocks. Their coordinates disappear, so the dilation factors can be chosen independently.

Let $\NLat=(V,\Lambda,B)$ and fix any primitive flag
\begin{equation}\label{eq:arbitrary-flag}
 0=A_0\subsetneq A_1\subsetneq\cdots\subsetneq A_l=\Lambda,
 \qquad F_i=A_i/A_{i-1},\quad b_i=\firstmin(F_i),\quad f_i=\rk F_i.
\end{equation}
Choose a basis $(v_{ih})_{1\leq i\leq l,\,1\leq h\leq f_i}$ of $\Lambda$ adapted to the flag by lifting a basis of each $F_i$ to $A_i$. For $t_i>0$ put
\[
 \Gamma(\mathbf t)=\bigoplus_{i,h}\Z t_i v_{ih}.
\]

\begin{lemma}[Dilation along a flag]\label{lem:flag-dilation}
For every choice of positive real $t_i$,
\begin{equation}\label{eq:flag-dilation}
 \lambda_1(B,\Gamma(\mathbf t))\geq\min_i t_i b_i,
 \qquad \frac{\det\Gamma(\mathbf t)}{\det\Lambda}=\prod_i t_i^{f_i}.
\end{equation}
For positive integers $t_i$, the determinant ratio is $[\Lambda:\Gamma(\mathbf t)]$.
\end{lemma}

\begin{proof}
Write $0\ne x=\sum_{i,h}z_{ih}t_i v_{ih}$ with $z_{ih}\in\Z$, and take the largest $i$ for which some $z_{ih}\ne0$. Then $x\in\spanR A_i$. Its image in $\spanR A_i/\spanR A_{i-1}$ is $t_i$ times a nonzero vector of $F_i$. The norm of this image is at most $\lVert x\rVert_{\NLat}$, so $\lVert x\rVert_{\NLat}\geq t_i b_i$. The determinant and index formulas follow from the adapted basis.
\end{proof}

For $R\geq0$, define the diameter concentration by
\begin{equation}\label{eq:concentration}
 \concentration_{\NLat}(R)=
 \max\{|S|:S\subseteq\Lambda,\ \diam_{\NLat} S\leq2R\}.
\end{equation}
For a nonempty set $S$, translating one point to the origin puts $S$ in $\Lambda\cap 2RB$, so the maximum is finite. For an origin-symmetric convex body $C$, its \emph{critical determinant} is
\begin{equation}\label{eq:critical-determinant}
 \criticaldet(C)=\inf\{\det\Gamma:\Gamma\text{ is a full-rank lattice with }
                          \Gamma\cap\operatorname{int} C=\{0\}\}.
\end{equation}
Such a lattice is called admissible for $C$. Put
\begin{equation}\label{eq:critical-functional}
 F_{\criticaldet}(\NLat)=\frac{\criticaldet(2B)}{\det\Lambda}.
\end{equation}
We use relative interiors in subspaces and choose compatible measures on a subspace and its quotient. Both functionals have value $1$ in rank zero.

\begin{proposition}[Products along a flag]\label{prop:flag-products}
For every primitive flag \eqref{eq:arbitrary-flag},
\begin{align}
 \concentration_{\NLat}(R)&\leq
 \prod_{i=1}^l\left(\left\lfloor\frac{2R}{b_i}\right\rfloor+1\right)^{f_i},
 \label{eq:flag-count}\\
 F_{\criticaldet}(\NLat)&\leq\prod_{i=1}^l(2/b_i)^{f_i}.
 \label{eq:flag-volume}
\end{align}
\end{proposition}

\begin{proof}
For \eqref{eq:flag-count} choose $t_i=\lfloor2R/b_i\rfloor+1$. Then $\lambda_1(B,\Gamma(\mathbf t))>2R$, so reduction modulo $\Gamma(\mathbf t)$ is injective on every set in \eqref{eq:concentration}. The index in Lemma~\ref{lem:flag-dilation} gives the bound.

For \eqref{eq:flag-volume} take $t_i=2/b_i$. Now $\lambda_1(B,\Gamma(\mathbf t))\geq2$, so $\Gamma(\mathbf t)$ is admissible for $2B$. The determinant in \eqref{eq:flag-dilation} gives the second bound.
\end{proof}

\subsection{The record products}\label{sec:discrete}

Apply Proposition~\ref{prop:flag-products} to the canonical flag of $\NLat$. By \eqref{eq:intro-records}, each $a_i$ occurs $d_i$ times in the record envelope. Hence
\begin{align}
 \concentration_{\NLat}(R)
 &\leq\prod_{i=1}^m\left(\left\lfloor\frac{2R}{a_i}\right\rfloor+1\right)^{d_i}
 =\prod_{j=1}^n\left(\left\lfloor\frac{2R}{\widehat p_j(\NLat)}\right\rfloor+1\right),
 \label{eq:concentration-profile}\\
 F_{\criticaldet}(\NLat)
 &\leq\prod_{i=1}^m(2/a_i)^{d_i}
 =\prod_{j=1}^n\frac2{\widehat p_j(\NLat)}.
 \label{eq:critical-profile}
\end{align}
For each prescribed profile, both bounds are sharp for the weighted maximum norm in Proposition~\ref{prop:sharp-products} below.

\begin{proof}[Proof of Theorem~\ref{thm:intro-classical-products}]
Put $D=K-K$ and $B_K=D/2$. Every difference of two points of $K\cap\Lambda$ belongs to $2B_K$. Thus $\#(K\cap\Lambda)\leq\concentration_{\NLat_K}(1)$. Substituting $a_i=2\rho_{s_i}(K,\Lambda)$ in \eqref{eq:concentration-profile} gives \eqref{eq:intro-HSX}.

Since $\operatorname{int}(K-K)=\operatorname{int}K-\operatorname{int}K$, the translates $K+\Gamma$ form a packing exactly when $\Gamma$ is admissible for $D$. Taking the supremum of the packing densities gives
\begin{equation}\label{eq:lattice-packing-density}
 \latticedensity(K)=\frac{\vol_n(K)}{\criticaldet(D)},
 \qquad
 F_{\criticaldet}(\NLat_K)=\frac{\vol_n(K)}{\latticedensity(K)\det\Lambda}.
\end{equation}
Equation~\eqref{eq:critical-profile} now gives
\begin{equation}\label{eq:HHX-product}
 \frac{\vol_n(K)}{\det\Lambda}
 \leq\latticedensity(K)\prod_{i=1}^m\rho_{s_i}(K,\Lambda)^{-d_i}.
 \qedhere
\end{equation}
\end{proof}

Adjoining $0$ and listing the record indices in increasing order gives $0=j_0<j_1<\cdots<j_m=n$, where $j_h=s_{m-h+1}$ for $h\geq1$. The parameter counting strict drops in both cited theorems is $m-1$. The exponents $j_h-j_{h-1}$ in \cite[Theorem~4.6]{HenkSchymuraXue2021} and \cite[Theorem~3.4]{HanHenkXue2026} are exactly $d_{m-h+1}$.

\begin{remark}[A record of multiplicity two]\label{rem:hex-record}
Let $H$ be the hexagonal lattice of first minimum $1$ in Remark~\ref{rem:planar-profiles}, and let $E=H\perp\tfrac12\Z$. Then
\[
 (p_3(E),p_2(E),p_1(E))=(1/2,1,\sqrt3/2).
\]
Indeed, quotienting by the last summand gives $H$, and every rank-two quotient retains a nonzero image of one of two independent vectors of length at most $1$. Finally, $\firstmin(E^*)=2/\sqrt3$ gives $p_1(E)=\sqrt3/2$. The profile is $((1/2,1),(1,2))$. The last two positions therefore contribute the same factor in each of the two products.
\end{remark}

\subsection{Optimality and sharpness}\label{sec:flag-optimality}

Put $r_i=\rk A_i$ in \eqref{eq:arbitrary-flag} and repeat each block minimum according to its rank. We compare the two lists
\[
 \beta_k=b_i\quad(r_{i-1}<k\leq r_i),
 \qquad \alpha_k=\widehat p_{n-k+1}(\NLat)\quad(1\leq k\leq n).
\]
For a weight $w$, merge each maximal run of consecutive blocks with equal $w(b_i)$ by deleting its intermediate stages.

\begin{theorem}[Optimal flags]\label{thm:optimal-flag}
Suppose $b_1\leq\cdots\leq b_l$. Then $\beta_k\leq\alpha_k$ for every $k$. For either
\[
 w(x)=\frac2x
 \qquad\text{or}\qquad
 w(x)=\left\lfloor\frac{2R}{x}\right\rfloor+1\quad(R\geq0)
\]
one has
\begin{equation}\label{eq:optimal-flag}
 \prod_{k=1}^n w(\alpha_k)\leq\prod_{k=1}^n w(\beta_k).
\end{equation}
Equality holds exactly when merging consecutive blocks of equal weight in each flag gives the same flag of primitive sublattices.
\end{theorem}

\begin{proof}
In any consecutive group of blocks the minimum of the resulting quotient equals the first block minimum. Indeed, iterating Lemma~\ref{lem:extension-clearance} gives the lower bound, and the first block is an isometric sublattice of that quotient. Applying this to the tail beginning with $F_i$, we obtain for $r_{i-1}<k\leq r_i$
\[
 b_i=\firstmin(\NLat/A_{i-1})\leq p_{n-r_{i-1}}(\NLat)
 \leq\widehat p_{n-k+1}(\NLat).
\]
Both weights are positive and nonincreasing, proving \eqref{eq:optimal-flag}. The same observation on consecutive groups shows that merging preserves the product. This proves sufficiency in the equality assertion.

Conversely, equality forces $w(\alpha_k)=w(\beta_k)$ at every position. If this common sequence drops strictly after position $k<n$, monotonicity of $w$ gives $t=\max\{\alpha_k,\beta_k\}<\min\{\alpha_{k+1},\beta_{k+1}\}$.
By Proposition~\ref{prop:threshold-structure}, $\thresholdkernel_t(\NLat)$ is the canonical stage of rank $k$. The other flag has a stage $A_i$ of the same rank, with $\firstmin(\NLat/A_i)=\beta_{k+1}>t$. Hence $\thresholdkernel_t(\NLat)\subseteq A_i$. Equal rank and primitivity give equality. These are precisely the stages retained in the two flags, apart from the common endpoints.
\end{proof}

Thus the canonical flag uniquely minimizes the volume product among flags with strictly increasing block minima. At a fixed radius, the floor function can conceal a jump. Equality of the counting products for every $R$ implies equality of the volume products by dividing by $R^n$ and letting $R\to\infty$. The next result concerns attainment of the bounds themselves.

\begin{proposition}[Simultaneous equality]\label{prop:sharp-products}
For every profile $((a_i,d_i))_{i=1}^m$, the pair
\begin{equation}\label{eq:profile-box}
 \Lambda=\bigoplus_{i=1}^m\Z^{d_i},\qquad
 K=\prod_{i=1}^m[0,2/a_i]^{d_i}
\end{equation}
realizes this profile on $\NLat_K$ and attains equality throughout Theorems~\ref{thm:intro-classical-products} and~\ref{thm:intro-polar-count}.
\end{proposition}

\begin{proof}
The primal and dual norms are
\[
 \lVert x\rVert_{\NLat_K}=\max_i a_i\lVert x_i\rVert_\infty,
 \qquad
 \lVert y\rVert_{\NLat_K^*}=\sum_i a_i^{-1}\lVert y_i\rVert_1.
\]
In either norm, order the coordinate vectors by increasing length, allowing ties. For a rank-$j$ quotient at least one of the first $n-j+1$ vectors has nonzero image. Quotienting by the first $n-j$ coordinate vectors attains the resulting upper bound for the first minimum. Thus $p_j$ equals the $(n-j+1)$-st length. Within each group of equal lengths the same argument gives packing semistability. The canonical flags therefore consist of coordinate groups in opposite orders.

On the dual side, $p_1,\ldots,p_n$ list the values $1/a_i$ in order of increasing $i$, with multiplicities $d_i$. All the packing minima of the corresponding polar block are $1/a_i$. Since $K$ tiles by translations of $\bigoplus_i(2/a_i)\Z^{d_i}$, we have $\latticedensity(K)=1$. Directly,
\[
 \#(K\cap\Lambda)=\prod_i(\lfloor2/a_i\rfloor+1)^{d_i},
 \qquad
 \frac{\vol_n(K)}{\det\Lambda}=\prod_i(2/a_i)^{d_i}.
\]
Since $B_K^\circ=2D^\circ$ gives $p_k(\NLat_K^*)=\rho_k(D^\circ,\Lambda^*)$, these values agree with all the stated products. The same count holds after any lattice translation, for arbitrary positive side lengths.
\end{proof}

More generally, the grid $\prod_i\{0,\ldots,\lfloor2R/a_i\rfloor\}^{d_i}$ has diameter at most $2R$ and attains \eqref{eq:concentration-profile} for every $R\geq0$. For a single block of rank $d$ and first minimum $a$, this example realizes both suprema in \eqref{eq:intro-weight} over all normed lattices. Writing $F_R(\NLat)=\concentration_{\NLat}(R)$, we obtain
\[
 W_{F_R}(a,d)=\left(\left\lfloor\frac{2R}{a}\right\rfloor+1\right)^d,
 \qquad W_{F_{\criticaldet}}(a,d)=(2/a)^d.
\]

\subsection{Products from the polar flag}\label{sec:polar-count}

We now use the canonical flag of $\NLat^*$. Its annihilators in $\Lambda$ give a second flag, on whose successive quotients we can apply both record products. The following extension inequalities allow us to combine the resulting estimates.

\begin{proposition}[Products under extensions]\label{prop:concentration-extension}
For every primitive $A\subseteq\Lambda$,
\begin{align}
 \concentration_{\NLat}(R)&\leq\concentration_A(R)\concentration_{\NLat/A}(R),
 \label{eq:concentration-extension}\\
 F_{\criticaldet}(\NLat)&\leq F_{\criticaldet}(A)F_{\criticaldet}(\NLat/A).
 \label{eq:critical-extension}
\end{align}
\end{proposition}

\begin{proof}
Projection to $\Lambda/A$ contracts distances. Each nonempty fibre of a set in \eqref{eq:concentration}, translated by one of its points, lies in $A$ and has diameter at most $2R$. Bounding the number of fibres and their sizes gives \eqref{eq:concentration-extension}.

For \eqref{eq:critical-extension}, write $U=\spanR A$ and $\pi:V\to V/U$. Choose lattices $\Gamma_U$ and $\Gamma_Q$ admissible for $2B\cap U$ and $2\pi B$, respectively. Adjoin to $\Gamma_U$ arbitrary lifts of a basis of $\Gamma_Q$. The resulting lattice $\Gamma$ has kernel $\Gamma_U$ under $\pi$ and determinant $\det\Gamma_U\det\Gamma_Q$. A nonzero vector in the kernel has norm at least $2$, and every other vector projects to one of norm at least $2$. Thus $\Gamma$ is admissible for $2B$. Taking the two infima independently and dividing by $\det\Lambda=\det A\det(\Lambda/A)$ proves the claim.
\end{proof}

The two proofs use the fibre argument of \cite[Section~4]{HenkSchymuraXue2021} and the lattice lifting in \cite[Theorem~3.4]{HanHenkXue2026}, respectively. Together with the sharp weights above, Proposition~\ref{thm:main-transfer} now recovers the primal bounds \eqref{eq:concentration-profile} and \eqref{eq:critical-profile}. To obtain the polar bounds we first iterate \eqref{eq:concentration-extension} and \eqref{eq:critical-extension} along the annihilator flag, then use the record envelope of each quotient separately.

We use the following notation for the canonical flag of $\NLat^*$ and its blocks.
\begin{equation}\label{eq:polar-flag-data}
 \begin{gathered}
 0=L_0\subsetneq L_1\subsetneq\cdots\subsetneq L_\ell=\Lambda^*,
 \qquad H_\nu=L_\nu/L_{\nu-1},\\
 e_\nu=\rk H_\nu,\qquad b_\nu=\firstmin(H_\nu),\qquad
 c_\nu=p_1(H_\nu),\qquad q_\nu=n-\rk L_\nu.
 \end{gathered}
\end{equation}
Thus $b_1<\cdots<b_\ell$ and $c_\nu\leq b_\nu$.
The data $(H_\nu,e_\nu)$ come from $\NLat^*$, whereas the data $(G_i,d_i)$ in
Theorem~\ref{thm:intro-classical-products} come from $\NLat$.

\begin{lemma}[Dual blocks and their packing minima]
\label{lem:polar-blocks}
Let $A_\nu=\{x\in\Lambda:y(x)=0\ \text{for all }y\in L_\nu\}$. Then
\begin{equation}\label{eq:annihilator-blocks}
 0=A_\ell\subsetneq\cdots\subsetneq A_0=\Lambda,
 \qquad A_{\nu-1}/A_\nu\cong H_\nu^*
\end{equation}
is a primitive flag with isometric quotient identifications. Moreover,
\begin{equation}\label{eq:polar-block-minima}
 p_j(H_\nu)\leq p_{q_\nu+j}(\NLat^*)\leq b_\nu
 \qquad(1\leq\nu\leq\ell,\ 1\leq j\leq e_\nu).
\end{equation}
\end{lemma}

\begin{proof}
Restriction maps $A_{\nu-1}$ onto the integral dual of
$L_\nu/L_{\nu-1}$, with kernel $A_\nu$. Indeed, extend a basis adapted to
$L_{\nu-1}\subset L_\nu$ to a basis of $\Lambda^*$ and prescribe the
integer values on this basis. This also proves primitivity of the
annihilators. On real spaces, a functional on $\spanR L_\nu$ vanishing on $\spanR L_{\nu-1}$ extends with the same norm by Hahn--Banach. Every such
extension still vanishes on $L_{\nu-1}$, so the quotient norm on
$A_{\nu-1}/A_\nu$ is exactly the dual norm of $H_\nu$.

For the first inequality in \eqref{eq:polar-block-minima}, let $J$ be a
primitive subgroup of $H_\nu$ with $\rk(H_\nu/J)=j$, and lift it to
$N\subseteq L_\nu$. The subgroup $N$ is primitive in $\Lambda^*$,
and $\NLat^*/N$ has rank $q_\nu+j$. Its primitive sublattice
$L_\nu/N\cong H_\nu/J$ has the same restricted quotient norm.
Semistability and the gap to the next block give
\[
 \firstmin(H_\nu/J)\leq b_\nu
 <\firstmin(\NLat^*/L_\nu),
\]
where the last minimum is $+\infty$ for $\nu=\ell$.
Lemma~\ref{lem:extension-clearance}, together with restriction to
$L_\nu/N$, therefore gives
$\firstmin(\NLat^*/N)=\firstmin(H_\nu/J)$.
Maximizing over $J$ proves the lower comparison. The upper comparison
is the record bound \eqref{eq:intro-records} for $\NLat^*$, since
$q_\nu<q_\nu+j\leq q_\nu+e_\nu$.
\end{proof}

To use the information inside a polar block $H$ of rank $e$, set
\[
 u_j(H)=\frac1{\widehat p_{e-j+1}(H^*)},
 \qquad \check p_j(H)=\min_{1\leq h\leq j}p_h(H)
 \qquad (1\leq j\leq e).
\]
Theorem~\ref{thm:weak-transference} applied to $H^*$ gives $u_j(H)\leq p_j(H)$. The sequence $u_j(H)$ is nonincreasing, so $u_j(H)\leq u_h(H)\leq p_h(H)$ whenever $h\leq j$. Hence
\begin{equation}\label{eq:polar-running-minimum}
 u_j(H)\leq\check p_j(H)\leq\min\{p_1(H),p_j(H)\}.
\end{equation}
The minimum starts afresh in each block. This step uses only transference for the record envelope.

We use the following two pairs $(F,\varphi)$, with $R\geq0$ fixed in the first case.
\[
 \begin{array}{ll}
 F(\NLat)=\concentration_{\NLat}(R),&\varphi(x)=\lfloor2Rx\rfloor+1,\\
 F(\NLat)=F_{\criticaldet}(\NLat),&\varphi(x)=2x.
 \end{array}
\]

\begin{proposition}[Products on the polar blocks]\label{prop:polar-blocks}
For either pair $(F,\varphi)$,
\begin{equation}\label{eq:polar-block-product}
 F(\NLat)\leq\prod_{\nu=1}^\ell F(H_\nu^*)
 \leq\prod_{\nu,j}\varphi(u_j(H_\nu))
 \leq\prod_{\nu,j}\varphi(\check p_j(H_\nu)),
\end{equation}
where $1\leq\nu\leq\ell$ and $1\leq j\leq e_\nu$. The last product satisfies both inequalities
\begin{align}
 \prod_{\nu,j}\varphi(\check p_j(H_\nu))
 &\leq\prod_{\nu=1}^\ell\varphi(c_\nu)^{e_\nu},
 \label{eq:polar-power}\\
 \prod_{\nu,j}\varphi(\check p_j(H_\nu))
 &\leq\prod_{\nu,j}\varphi(p_j(H_\nu))
 \leq\prod_{k=1}^n\varphi(p_k(\NLat^*)).
 \label{eq:polar-full}
\end{align}
\end{proposition}

\begin{proof}
Apply Proposition~\ref{prop:concentration-extension} along \eqref{eq:annihilator-blocks}. On each $H_\nu^*$, the record bound \eqref{eq:concentration-profile} or \eqref{eq:critical-profile} gives the product in $u_j(H_\nu)$ after reversing the indices. Now use \eqref{eq:polar-running-minimum} and the monotonicity of $\varphi$. For the last step in \eqref{eq:polar-full}, apply \eqref{eq:polar-block-minima} and observe that the intervals $q_\nu<k\leq q_\nu+e_\nu$ partition $\{1,\ldots,n\}$.
\end{proof}

The power product in \eqref{eq:polar-power} retains the ranks $e_\nu$ of the polar flag. Since $c_\nu=1/\firstmin(H_\nu^*)\leq b_\nu$, it is at most $\prod_\nu\varphi(b_\nu)^{e_\nu}$, the bound using only the polar profile.

\begin{proof}[Proof of Theorem~\ref{thm:intro-polar-count}]
For $D=K-K$, the unit ball of $\NLat_K^*$ is $B_K^\circ=2D^\circ=D^\circ-D^\circ$. Consequently, in the convention of \eqref{eq:rho-normalization},
\begin{equation}\label{eq:polar-normalization}
 p_k(\NLat_K^*)=\rho_k(D^\circ,\Lambda^*).
\end{equation}
Use \eqref{eq:polar-block-product} and \eqref{eq:polar-full} for $\NLat_K$, first with $\#(K\cap\Lambda)\leq\concentration_{\NLat_K}(1)$ and then with \eqref{eq:lattice-packing-density}. Proposition~\ref{prop:sharp-products} gives the equality examples.
\end{proof}

For comparison, \cite[Proposition~4.1]{HenkSchymuraXue2021} bounds the same count by $\prod_{i=1}^n(\lfloor\lambda_i(D^\circ,\Lambda^*)\rfloor+1)$, where $\lambda_i(C,\Gamma)$ is the least $t>0$ for which $tC$ contains $i$ linearly independent vectors of $\Gamma$. By \cite[Proposition~1.1]{HenkSchymuraXue2021},
\[
 2\rho_j(D^\circ,\Lambda^*)\leq\lambda_{n-j+1}(D^\circ,\Lambda^*).
\]
Thus the global product in \eqref{eq:intro-polar-count} is at most this bound factor by factor, with the indices reversed.

\subsection{Comparing the products}\label{sec:product-comparisons}

For either weight $\varphi$ of Proposition~\ref{prop:polar-blocks}, Theorem~\ref{thm:weak-transference} gives
\begin{equation}\label{eq:record-polar-comparison}
 \prod_i\varphi(1/a_i)^{d_i}
 =\prod_{k=1}^n\varphi\bigl(1/\widehat p_{n-k+1}(\NLat)\bigr)
 \leq\prod_{k=1}^n\varphi(p_k(\NLat^*)).
\end{equation}
Both the primal record product and the product in the running minima $\check p_j(H_\nu)$ therefore refine the global polar product.

\smallskip
\noindent\emph{When both flags have one block.}
Suppose first that $\NLat$ is packing-semistable and put $a=\firstmin(\NLat)$. Then $\widehat p_j(\NLat)=a$ for all $j$. By Theorem~\ref{thm:weak-transference} and \eqref{eq:dual-section-minimum}, every $p_k(\NLat^*)$ is at least $1/a$, with equality at $k=1$. Hence
\begin{equation}\label{eq:semistable-prefix}
 \min_{1\leq h\leq k}p_h(\NLat^*)=\frac1a
 =\frac1{\widehat p_{n-k+1}(\NLat)}
 \qquad(1\leq k\leq n).
\end{equation}
If $\NLat^*$ is also packing-semistable, its sole block is $H_1=\NLat^*$. The left side of \eqref{eq:semistable-prefix} is then exactly $\check p_k(H_1)$. Thus the two bounds agree factor by factor for either weight $\varphi$.

For the cyclic body $K=B$ in Proposition~\ref{prop:cyclic-minima}, we have $1/a=c$. The polar packing minima are $c,\ldots,c,A$. Since $1/2<c<1<A<3/2$, Theorems~\ref{thm:intro-classical-products} and~\ref{thm:intro-polar-count} give the following upper bounds.
\[
 \begin{array}{c|ccc}
  &\text{Primal records}&\text{Polar running minima}&\text{Global polar}\\ \hline
  \#(B\cap\Z^n)&2^n&2^n&3\cdot 2^{n-1}\\
  \vol_n(B)/\latticedensity(B)&(2c)^n&(2c)^n&2A(2c)^{n-1}
 \end{array}
\]
Replacing the last polar minimum $A$ by $c$ strictly improves both global bounds. The two refined counting bounds coincide even though $B\cap\Z^n=\{0\}$, since $p_n(\NLat)=1/c>1$.

\smallskip
\noindent\emph{When the polar flag has several blocks.}
The minimum in \eqref{eq:semistable-prefix} starts at the first index of the entire dual lattice. In Theorem~\ref{thm:intro-polar-count} it starts afresh in each block. Even when $\NLat$ has just one block, this distinction allows either bound to be smaller. The flag obtained by inserting the canonical flags of $H_\nu^*$ into \eqref{eq:annihilator-blocks} has increasing minima within each part, but at a boundary the minimum can decrease. This explains why both orderings are consistent with Theorem~\ref{thm:optimal-flag}.

\begin{remark}[Two orderings in rank three]\label{rem:polar-shear-gain}
Put $h=2/\sqrt3$, $q=21/20$, and let $E_t$ be the Euclidean lattice with basis
\[
 u=(h,0,0),\qquad v=(h/2,1,0),\qquad w_t=(th,0,q),
 \qquad t\in\{1/3,2/5\}.
\]
Write $a_t=\lVert w_t\rVert$, so $a_t^2=q^2+4t^2/3$. Then
\[
 a_{1/3}^2=\frac{13507}{10800},\qquad a_{2/5}^2=\frac{1579}{1200},
 \qquad 1<q<a_t<h.
\]
The horizontal lattice $\Z u+\Z v$ is hexagonal with first minimum $h$. A vector $iu+jv+kw_t$ has length at least $2q$ if $|k|\geq2$. For $|k|=1$ and $j\ne0$ its squared length is at least $1+q^2$. For $|k|=1$ and $j=0$, minimizing $|i+kt|$ gives $i=0$. Hence $\firstmin(E_t)=a_t$.

In the order $w_t,u,v$, the three successive rank-one quotient lengths are
\[
 a_t,\qquad hq/a_t,\qquad 1,
\]
as the first two vectors span a parallelogram of area $hq$ in the $xz$-plane. Since $(hq)^2=147/100<a_t^4$, \eqref{eq:flag-quotient-bound} gives $M(E_t)=a_t$. The primal flag has the single block $(a_t,3)$.

In $E_t^*$ the vertical sublattice is $\Z(0,0,1/q)$. Projection onto the horizontal plane gives the dual $H$ of $\Z u+\Z v$, since each $y=(y_1,y_2)$ in this dual lifts with last coordinate $-th y_1/q$. Thus $H$ is hexagonal with first minimum $1$ and determinant $\delta=\sqrt3/2$. As $1/q<1$, the vertical line and $H$ are the successive canonical blocks by Lemma~\ref{lem:first-block-criterion}. Their lists of packing minima, and the global list, are
\[
 (1/q),\quad(\delta,1),\qquad
 (p_1(E_t^*),p_2(E_t^*),p_3(E_t^*))=(1/a_t,1,1/q).
\]
Here we used \eqref{eq:dual-section-minimum} and the record identities. The two minima along the annihilator flag are $h$ and $q$, in decreasing order.

For volume take $K=B_2^3$, the Euclidean unit ball. Write both estimates as upper bounds for $\vol_3(K)/\det E_t$. After division by $2^3\latticedensity(K)$, the primal and polar bounds are, respectively,
\[
 a_t^{-3}\qquad\text{and}\qquad \delta^2/q=5/7.
\]
Since $a_{1/3}^6<49/25<a_{2/5}^6$, the product in the polar running minima is smaller for $t=1/3$ and the primal product for $t=2/5$.

For counting fix $t=1/3$. At $R=9/16$ one has $q<a_t<2R<h$. Thus the primal product is $8$, while the polar running minima $(1/q,\delta,\delta)$ give $2$. The set $\{0,w_t\}$ attains this bound for $\concentration_{E_t}(R)$, and the ball $w_t/2+RB_2^3$ contains exactly these two lattice points. At $R=17/16$ we have $2q<2R<2a_t$. The primal product stays at $8$, while the polar product increases to $3\cdot2^2=12$. These comparisons also apply to the bounds for the number of lattice points in any translate of $RB_2^3$, since passing to its difference norm divides each primal length by $R$ and multiplies each dual length by $R$.
\end{remark}

\smallskip
\noindent\emph{The gain from taking running minima.}
Even for a single polar block $H$, taking $\check p_j(H)$ can give a strictly smaller bound than either repeating $p_1(H)$ or using all the $p_j(H)$.

\begin{remark}[A drop inside one polar block]\label{rem:polar-weight-comparison}
Let
\[
 D_3=\{z\in\Z^3:z_1+z_2+z_3\in2\Z\},\qquad
 G=2^{-1/2}D_3,\qquad L=G\perp\Z,\qquad E=L^*.
\]
The vectors $(1,1,0),(0,1,1),(1,0,1)$ have determinant of absolute value $2$ and form a basis of $D_3$. After scaling, they are pairwise nonorthogonal unit vectors. Thus $L$ has minimum $1$ and a basis of unit vectors, so it is packing-semistable. Since
\[
 G^*=\sqrt2\bigl(\Z^3\cup((1/2,1/2,1/2)+\Z^3)\bigr),
 \qquad\firstmin(G^*)=\sqrt{3/2},
\]
we have $p_1(L)=p_3(L)=p_4(L)=1$. For $p_3$ use the quotient by the last summand.

In fact $p_2(L)<1$. Otherwise a maximizing rank-two quotient would have minimum $1$. Each of the three unit vectors of $G$ above would then lie either in the kernel plane or in its orthogonal complement, since a nonzero projection must have length $1$. Pairwise nonorthogonality puts all three in the same plane, contradicting independence.

At $R=1/2$ the polar power product is $16$ and the product in all the block minima is $8$. The running minima $(1,p_2(L),p_2(L),p_2(L))$ give $2$. This also equals the primal record product, since the last summand is the first block of $E$ and every later level exceeds $1$.
\end{remark}

\begin{samepage}
The table compares the bounds for $\concentration_E(R)$. The three middle columns use $p_1(H_\nu)$ repeated $e_\nu$ times, all $p_j(H_\nu)$, and $\check p_j(H_\nu)$, respectively. Comparing the first and third rows shows that the powers and the products of all block minima can occur in either order.
\[
\begin{array}{cc|ccccc}
 E & R &\text{Primal}&\text{Powers}&\text{Block minima}
   &\text{Running minima}&\text{Global polar}\\ \hline
 E_{1/3}&9/16  &8&2&4&2&8\\
 E_{1/3}&17/16 &8&12&18&12&18\\
 G^*\perp\Z&1/2&2&16&8&2&8
\end{array}
\]
\par\end{samepage}

For the fixed lattice $E_{1/3}$ the primal bound stays at $8$ as $R$ increases from $9/16$ to $17/16$, while the bound from the polar running minima rises from $2$ to $12$. For volume the order reverses when we keep the ball fixed and vary the shear in Remark~\ref{rem:polar-shear-gain}. Thus either flag can give the sharper bound for each problem in dimension three.

\section*{Declaration of AI assistance}
GPT-6 Astra assisted with language improvement and proof refinement.

\providecommand{\bysame}{\leavevmode\hbox to3em{\hrulefill}\thinspace}
\providecommand{\MR}{\relax\ifhmode\unskip\space\fi MR }
\providecommand{\MRhref}[2]{%
  \href{http://www.ams.org/mathscinet-getitem?mr=#1}{#2}
}
\providecommand{\href}[2]{#2}


\begin{thebibliography}{10}

\bibitem{ChenJeannin2023}
Huayi Chen and Marion Jeannin, \emph{{Harder--Narasimhan} games}, 2023, arXiv
  preprint, version 1, arXiv:2306.08283.
  \url{https://arxiv.org/abs/2306.08283}.

\bibitem{Grayson1984}
Daniel~R. Grayson, \emph{Reduction theory using semistability}, Comment. Math.
  Helv. \textbf{59} (1984), no.~4, 600--634. \doi{10.1007/BF02566369}.

\bibitem{HanHenkXue2026}
Mei Han, Martin Henk, and Fei Xue, \emph{Packing minima of convex bodies},
  2026, arXiv preprint, version 1, arXiv:2601.13937.
  \url{https://arxiv.org/abs/2601.13937}.

\bibitem{HarderNarasimhan1975}
G{\"u}nter Harder and M.~S. Narasimhan, \emph{On the cohomology groups of
  moduli spaces of vector bundles on curves}, Math. Ann. \textbf{212} (1975),
  no.~3, 215--248. \doi{10.1007/BF01357141}.

\bibitem{Henk2002}
Martin Henk, \emph{Successive minima and lattice points}, Rend. Circ. Mat.
  Palermo (2) Suppl. (2002), no.~70, part I, 377--384, Theorem numbering from
  \href{https://arxiv.org/abs/math/0204158v1}{arXiv:math/0204158v1}.

\bibitem{HenkSchymuraXue2021}
Martin Henk, Matthias Schymura, and Fei Xue, \emph{Packing minima and lattice
  points in convex bodies}, Mosc. J. Comb. Number Theory \textbf{10} (2021),
  no.~1, 25--48, Numbered statements are cited from arXiv:2005.02234v1.
  \doi{10.2140/moscow.2021.10.25}.

\bibitem{KaibRitter}
Michael Kaib and Harald Ritter, \emph{Block reduction for arbitrary norms},
  Manuscript,
  \href{https://www.researchgate.net/publication/2712916_Block_Reduction_for_Arbitrary_Norms}{author's
  version on ResearchGate, item~2712916}.

\bibitem{Li2024}
Yao Li, \emph{Categorification of {Harder--Narasimhan} theory via slope
  functions valued in totally ordered sets}, Manuscripta Math. \textbf{173}
  (2024), no.~3--4, 1233--1271, Numbered statements are cited from
  arXiv:2107.07743v2. \doi{10.1007/s00229-023-01487-2}.

\bibitem{Malikiosis2012}
Romanos-Diogenes Malikiosis, \emph{A discrete analogue for {Minkowski}'s second
  theorem on successive minima}, Adv. Geom. \textbf{12} (2012), no.~2,
  365--380, Theorem numbering from
  \href{https://arxiv.org/abs/1001.3729v1}{arXiv:1001.3729v1}.
  \doi{10.1515/advgeom-2012-0002}.

\bibitem{OrdentlichErezNazer2013}
Or~Ordentlich, Uri Erez, and Bobak Nazer, \emph{Successive integer-forcing and
  its sum-rate optimality}, Proc. 51st Annual Allerton Conference on
  Communication, Control, and Computing, IEEE, 2013, Numbering from
  \href{https://arxiv.org/abs/1307.2105v1}{arXiv:1307.2105v1}, pp.~282--292.
  \doi{10.1109/allerton.2013.6736536}.

\bibitem{RogersShephard1958}
C.~A. Rogers and G.~C. Shephard, \emph{Convex bodies associated with a given
  convex body}, J. London Math. Soc. \textbf{33} (1958), no.~3, 270--281.
  \doi{10.1112/jlms/s1-33.3.270}.

\bibitem{Stuhler1976}
Ulrich Stuhler, \emph{Eine {B}emerkung zur {R}eduktionstheorie quadratischer
  {F}ormen}, Arch. Math. (Basel) \textbf{27} (1976), no.~6, 604--610.
  \doi{10.1007/BF01224726}.

\bibitem{VazquezVelasco2026}
Adri{\'a}n V{\'a}zquez~Velasco, \emph{The packing-minima transference
  conjecture fails at every interior index}, Online manuscript {R217},
  \emph{kiwi-math-slopdrop}, 14 December 2026,
  \href{https://github.com/aadrianvv/kiwi-math-slopdrop/blob/5fbde964a49f136685eb7945333ab13cebb08013/results/discrete-geometry-and-tilings/r217-packing-minima-transference/PROOF.md}{GitHub,
  commit \texttt{5fbde964}}.

\end{thebibliography}
\end{document}